\documentclass[11pt,reqno]{amsart}
\usepackage{amsmath,amssymb,mathtools}
\usepackage[margin=1.13in,headheight=15pt,headsep=17pt]{geometry}
\usepackage{xcolor}
\definecolor{ink}{RGB}{16,68,91}
\usepackage[unicode,colorlinks=true,citecolor=ink,linkcolor=ink,urlcolor=ink]{hyperref}
\hypersetup{pdftitle={Fourier's law in the rare-collision limit of a ball-piston chain with stochastic boundary baths},pdfauthor={Sibo Peng, Chen Deng, Yuntao Zou}}
\allowdisplaybreaks[2]
\newtheorem{theorem}{Theorem}
\newtheorem{lemma}[theorem]{Lemma}

\newtheorem{pathlemma}{Lemma}

\numberwithin{equation}{section}
\newcommand{\E}{\mathbb E}
\newcommand{\Prob}{\mathbb P}
\newcommand{\R}{\mathbb R}
\newcommand{\ind}{\mathbf 1}
\newcommand{\G}{\mathcal G}
\newcommand{\LL}{\mathcal L}
\newcommand{\Fh}{\widehat F}
\newcommand{\Ft}{\widetilde F}
\newcommand{\eps}{\varepsilon}

\newcommand{\TV}{\mathrm{TV}}
\newcommand{\Cov}{\operatorname{Cov}}
\newcommand{\Var}{\operatorname{Var}}

\begin{document}
\title[Fourier's law in the rare-collision limit]{Fourier's law in the rare-collision limit of a ball--piston chain with stochastic boundary baths}
\author{Sibo Peng}
\address{Huazhong University of Science and Technology, Wuhan 430074, Hubei, China}
\email{kuhaizhongdebailanren@gmail.com}
\author{Chen Deng}
\address{Huazhong University of Science and Technology, Wuhan 430074, Hubei, China}
\email{sunnyorange.andrew@gmail.com}
\author{Yuntao Zou}
\address{Huazhong University of Science and Technology, Wuhan 430074, Hubei, China}
\email{zouyuntao@hust.edu.cn}
\date{}
\begin{abstract}
We study an alternating chain of planar balls and one-dimensional pistons with elastic collisions in the bulk and stochastic heat baths at fixed temperatures $T_L>T_R>0$. At fixed chain length and on a bounded interval of rescaled time, we derive a Markov energy exchange process as the contact depth tends to zero. The initial positions are uniform on the legal configuration space and the velocities are independent Maxwellians. The proof compares trajectories with fixed endpoint positions and averages a common piston phase over two ball trajectories. For the limiting exchange process, we prove that the stationary current satisfies $nJ_n\to(2K/3)(T_L^{3/2}-T_R^{3/2})$ for a positive variational constant $K$. Entropy inequalities on subintervals yield local gamma equilibrium and a temperature profile for which $T^{3/2}$ is affine. We obtain the same current formula and local equilibrium for the mechanical system by taking the rare-collision, long-time and large-system limits in that order. The mechanical conclusions concern the mean current in rescaled time and the time-averaged laws. At fixed small contact depth we exhibit singular invariant laws with zero current. The stationary behavior selected by the specified initial law at fixed contact depth remains open.
\end{abstract}
\maketitle

\section{Introduction}

A ball can transfer energy to a piston only when the two meet in a small part of a billiard cell. Two questions arise on different time scales. Which process describes many such encounters when the contact region shrinks? What current does that process carry in a long chain between reservoirs whose temperatures differ by a fixed amount?

B\'alint, Gilbert, N\'andori, Sz\'asz and T\'oth \cite{ball} computed the collision statistics and proposed a Markov description of the ball--piston gas. Related exchange models for confined gases were studied in \cite{GG08}. The distinction between a single-collision average and a transport coefficient becomes important for nongradient dynamics \cite{GG17,Sasada}. We retain the dynamical correction through an orthogonal projection. We work with one specific pair of boundary kernels, including their energy-dependent rates.

We first analyze the exchange chain in its own right. The stationary current is constant across bonds, but its expression contains unbounded functions of the energies. Direct passage to a limit in this expression would require tail estimates at the scale of the current. Instead we track the mean absolute value of one velocity component and test stationarity on subintervals. The entropy flux at a cut admits a one-sided estimate. The resulting inequalities become equalities because the two boundary values constrain the same monotone function. This also gives a way to recover local equilibrium.

Sections~\ref{sec:mech}--\ref{sec:passage} connect the exchange chain to the billiard. We derive a finite-time process limit for the specified random preparation. Its key estimate, Lemma~\ref{lem:split}, compares trajectories before and after a small phase translation at a prescribed time. Fixing both endpoint positions controls the change of volume over long collision histories. We then use a common-phase calculation for two ball trajectories to identify the energy process. The current formula takes the contact depth to zero at fixed length and observation time before taking either macroscopic limit. The stochastic boundary rule is an input throughout. Section~\ref{sec:occup} identifies the corresponding occupation laws. Section~\ref{sec:scope} explains why the choice of a stationary mechanical law matters even for a finite chain.

\subsection{The energy process}
Let $n\ge2$ be even. At site $i$ write $x_i\ge0$ for the energy, $r_i=2$ for odd $i$ (a ball) and $r_i=1$ for even $i$ (a piston), and $\alpha_i=r_i/2$. We write
\[
 \gamma_{\alpha,T}(dx)=
 \frac{x^{\alpha-1}e^{-x/T}}{\Gamma(\alpha)T^\alpha}\,dx,
 \qquad \gamma_T=\bigotimes_i\gamma_{\alpha_i,T},
\]
on the indicated sites, and put $\gamma_0=\delta_{\boldsymbol 0}$. Bond $i$ joins sites $i,i+1$. In ball and piston order the update and its rate measure are
\begin{equation}\label{eq:Q}
\begin{gathered}
 (b,p)\longmapsto(b+p-y,y),\qquad y=bu,\qquad w=\max(\sqrt p,\sqrt y),\\
 Q(b,p;du)=\pi w\,\nu(du),\qquad \nu(du)=\frac{du}{\pi\sqrt{u(1-u)}} .
\end{gathered}
\end{equation}
The parameter $u$ ranges over $(0,1)$. Write $\epsilon_i=1$ for a ball on the left and $-1$ otherwise. The energy transported to the right is $d_i=\epsilon_i(y-p)$. Bath bonds $0,n$ replace the energy $x$ at the adjacent site by $y$ at rate
\begin{equation}\label{eq:bath}
 B_a(x,dy)=(1+\sqrt x+\sqrt y)\gamma_{\alpha,T_a}(dy),
 \qquad a=L,R,
\end{equation}
where $\alpha$ belongs to that site. Set $d_0=y-x$ and $d_n=x-y$. Denote any of these rate kernels by $Q_i$, the updated state by $x'$, and the increment of $g$ by $\Delta_i g=g(x')-g(x)$. Thus $\LL g=\sum_{i=0}^n\int Q_i\Delta_i g$. We use the convention that $\int Q_i U$ integrates the mark at fixed initial state.

On the infinite alternating chain, a field $U$ consists of two functions of the ordered pair of energy configurations at a jump, one for each representative bond $i=1,2$, extended by translations through two sites. Fields are antisymmetric under reversal. The Hilbert space is the completion of bounded local fields for the inner product
\begin{equation}\label{eq:var}
 (U,V)_1=\tfrac14\sum_{i=1}^2\E_{\gamma_1}\int Q_i U_iV_i,\qquad
 (Dg)_i=\sum_{k\in\mathbb Z}\Delta_i(\tau_{2k}g).
\end{equation}
Here $\tau_j$ moves the support by $j$ sites. Each sum defining $Dg$ is finite for local $g$. Let $\G$ be the closed span of these gradients for bounded local functions. Define
\[
 R=\operatorname{proj}_{\G^\perp}d,\qquad K=\|R\|_1^2
       =\inf_g\|d-Dg\|_1^2 .
\]
In particular the variation includes dependence on arbitrarily many sites. To describe the temperature, set $h_i(x)=\int\sqrt{xu}\,\nu(du)$ at a ball and $h_i(x)=\sqrt{x}$ at a piston. These are the conditional means of an absolute velocity component in the normalization $|z_i|^2=x_i$.

\begin{theorem}[Stationary exchange chain]\label{thm:main}
For fixed $T_L>T_R>0$ the process has a unique invariant probability $\mu_n$. Its mean rightward current $J_n=\E_{\mu_n}\int Q_i d_i$ is independent of $i$. We have $0<K<\infty$ and, along even lengths,
\begin{align}
 nJ_n&\longrightarrow j=\tfrac{2K}{3}(T_L^{3/2}-T_R^{3/2}),\label{eq:main}\\
 T_*(u)&=\big((1-u)T_L^{3/2}+uT_R^{3/2}\big)^{2/3},
 \qquad j=-K\sqrt{T_*}\,T_*'.\label{eq:temp}
\end{align}
With $m_i=\E_{\mu_n}h_i(x_i)$,
\[
 \max_{1\le i\le n}|\pi m_i^2-T_*(i/(n+1))|\longrightarrow0.
\]
Every fixed window with fixed starting parity and starting position $i/(n+1)\to u\in[0,1]$ converges in law to the corresponding marginal of $\gamma_{T_*(u)}$. Finally,
\[
 n^{-1}\sum_{i=1}^n x_i\delta_{i/n}
 \ \xrightarrow{\ \Prob\ }\ \tfrac34T_*(u)\,du
\]
in the weak topology of finite measures on $[0,1]$.
\end{theorem}

The empirical assertion concerns typical configurations. Convergence of the individual means $\E_{\mu_n}x_i/\alpha_i$ uniformly in $i$ would require an additional uniform integrability argument. Here the current is a stationary expectation for every $n$, and no small-temperature-difference limit is taken.

\section{Finite chains and entropy production}\label{sec:finite}

\subsection{Existence, moments and uniqueness}
Write $H_0=\sum_i x_i$. The total rate $\Lambda$ lies between $2$ and $C_n(1+\sqrt{H_0})$. Energy increases only at a bath with $y>x$, where the rate factor is at most $1+2\sqrt y$. All positive jump moments per unit time are therefore uniformly bounded for fixed bath temperatures. Stopping at a large energy level proves nonexplosion, since rates are bounded below that level.

The embedded transition $P$ preserves bounded continuous functions by dominated convergence. Starting with $H_0\ge1$, move energy from a largest site to the left by prescribed consecutive jumps with $u\in[1/4,3/4]$, and refresh the left site into $[0,1]$. At each step the receiving site gets at least a quarter of the donor's energy. Each prescribed rate is at least $c_n\sqrt{H_0}$ until the refresh. Thus for sufficiently large $H_0$ a fixed fraction of the energy is removed with probability at least $p_n>0$ within $n$ jumps. Adding all positive increments up to jump $n$ gives an upper bound even if this event fails. Expanding its $k$th power and absorbing lower orders gives, for each integer $k\ge1$,
\begin{equation}\label{eq:drift}
 P^n H_0^k\le (1-\eta_{n,k})H_0^k+C_{n,k},\qquad \eta_{n,k}>0 .
\end{equation}
The Ces\`aro laws of the embedded chain from a point are tight with bounded moments of every fixed order. A weak limit $\xi$ is invariant. Normalizing $\xi/\Lambda$ gives a stationary law for the continuous process by balance of jump flows.

A sweep consists of a left refresh followed in order by bonds $1,\ldots,n-1$. From an interior state the output determines the refresh by total energy and the successive transfers by prefix sums. In the marks $y$ this change of variables has absolute Jacobian one. Starting on a face, a preliminary sweep with positive refresh and interior fractions gives positive ball energies even if some piston energies vanish. In the next sweep every participating ball has positive energy, and the output has a density. Both sweeps followed by no further jump before time one have positive probability. Absolute continuity persists under jumps, by the equilibrium reversal below and the bath densities. Consequently a stationary singular part of positive mass would strictly decrease.

For two interior inputs choose common positive targets $t_j$ small at even sites and large at odd sites. Determine the required energy just before each site's turn recursively by $a_n=t_n$, $a_j=t_j+a_{j+1}-x_{j+1}$. All $a_j$ are positive for sufficiently large odd targets. At odd $j<n$ the mark must satisfy $0<a_{j+1}<a_j$, equivalent to $t_j>x_{j+1}$. At even $j<n$ it must satisfy $0<t_j<x_{j+1}$. These strict inequalities give a common open box of positive output density. Hence the two time-one laws overlap. Applying the transition to the positive and negative parts of the difference of distinct invariant probabilities would strictly decrease its variation.

\subsection{Reversal}
Independently lift each energy to a uniform direction $z_i$ of length $\sqrt{x_i}$. Under $\gamma_T$ each component has density $g_T(v)=(\pi T)^{-1/2}e^{-v^2/T}$. Exchanging the first ball component with the piston preserves the Gaussian product and the rate $\pi w$. The square fraction of that component has law $\nu$, so this proves bulk detailed balance. A bath at its own temperature has the same symmetry upon adjoining the fresh vector. We use the lift only to evaluate tests radial at each site and to represent jump flows.

Let $F_i=\mu_n Q_i$ include both states, let $F_i^*$ reverse them, and set
\[
 D_i=\int\log(dF_i/dF_i^*)\,dF_i,\quad
 I(F)=\int\frac{(dF-dF^*)^2}{dF+dF^*},\qquad
 D=\sum_{i=0}^n D_i .
\]
Fractions of measures use densities in any common dominating measure. Testing the site energies gives constant current. With $r=d\mu_n/d\gamma_{T_R}$ and $\Delta\beta=T_R^{-1}-T_L^{-1}$, reversal yields
\[
 \log(dF_i/dF_i^*)=\log r(x)-\log r(x')+
       \ind_{\{i=0\}}\Delta\beta\, d_0 .
\]
Zero-density sets receive no flow by stationarity, so the two directions are equivalent. The negative part on the left is integrable by $-t\log t\le 1/e$ and finite flow mass. The bath term is integrable. Clip both log densities to $[-b,b]$. The total integral of their difference is zero by equal marginals, and its two parts increase separately as $b$ increases. Thus
\begin{equation}\label{eq:entropy}
 D=\Delta\beta\,J_n,\qquad I(F_i)\le D_i,\qquad
 \left|\int U\,dF\right|^2\le\tfrac12 I(F)\int U^2\,dF .
\end{equation}
The inequality for $I$ uses $(a-b)\log(a/b)\ge 2(a-b)^2/(a+b)$ after symmetrization. The last estimate follows by writing an antisymmetric integral against $(F-F^*)/2$. The lift preserves $D_i$ and $I(F_i)$ since the density ratio depends only on the energies. The left bath has bounded positive drift, so $0\le J_n\le C$. From now on $C$ is independent of $n$ unless a subscript or the text indicates otherwise.

\section{Entropy on intervals and the current scale}\label{sec:cuts}

\subsection{Velocity smoothing}
Let $Z=Z^0+\sigma G$, with $Z^0$ the stationary lift, $G$ an independent standard normal vector of dimension $3n/2$ and $\sigma=n^{-32}$. Denote the law of $Z$ by $\lambda$, the new energies by $X_j=|Z_j|^2$ and their sum by $H$. Move the noise with the exchanged components and give a new bath vector independent noise. Write $\Fh_i$ for the resulting pushforward of the true flow, and $\Ft_i$ for the flow obtained by evaluating the rate on the noisy variables. In the latter flow the fresh bath temperature is $\theta_a=T_a+2\sigma^2$. For sitewise radial tests $f$ of polynomial growth,
\begin{equation}\label{eq:smooth}
 \sum_i\int\Delta_i f\,d\Fh_i=0,\quad
 I(\Fh_i)\le D_i,\quad \|\Fh_i-\Ft_i\|_{\TV}\le C\sigma,\quad
 I(\Ft_i)\le D_i+C\sigma .
\end{equation}
Indeed noise averaging preserves radiality. The same randomization in both directions contracts $I$ by conditional Cauchy--Schwarz. The rates are Lipschitz in the finitely many velocities involved, and $(a-b)^2/(a+b)$ is Lipschitz on the nonnegative quadrant. We take total variation to mean the mass of the variation measure. The comparisons remain true after projection onto an interval containing the affected sites.

\subsection{Fixed energy shells}\label{sec:shell}
For an interval $B$ with at least two sites put $S_B=\sum_{j\in B}X_j$ and $A_B=\sum_{j\in B}\alpha_j$. Let $\lambda^B$ keep the exterior and $S_B$ unchanged and resample the velocities in $B$ uniformly on the sphere of radius $\sqrt{S_B}$. Conditional on the exterior and the sum, let $g$ be the density relative to this uniform law $\omega_S$.
\begin{lemma}\label{lem:shell}
For every fixed length,
\[
 \E\left[\sqrt{S_B}\int(\sqrt g-1)^2\,d\omega_S\right]
 \le C_{|B|}\sum_{i\subset B}I(\Ft_i),
\]
where $i\subset B$ denotes an internal bond.
\end{lemma}
\begin{proof}
On the unit energy simplex uniformize the internal generator at twice an upper bound on its total rate. On a pair of sum bounded below, two prescribed steps give a density bounded below for the piston fraction on every $[\delta,1-\delta]$. First restrict the arcsine mark to $[\delta/4,\delta/2]$. This has uniformly positive rate because one of the initial fractions is at least $1/2$. The new piston fraction is at most $\delta/2$, so the second step covers the indicated interval with a uniform lower density.

For $q=|B|$, start at a largest site, move to the right end, then sweep to the left end, leaving an absolute amount in $[\zeta,2\zeta]$ at each step with $\zeta<1/(20q^2)$. The moving amount stays bounded below by $1/q-4q\zeta$. From the left end sweep right, leaving successive amounts in a sufficiently small box about $1/q$. Each desired split stays in a compact subinterval of $(0,1)$ in fraction coordinates. The pair estimate supplies a common lower density on this box in the first $q-1$ output coordinates. Self-loops fill unused steps. Thus some fixed power of the uniformized kernel dominates a positive multiple of a common probability.

Integrating squared differences against that minorization controls variance under the invariant shell law. The squared difference over $k$ steps is bounded in expectation by $k^2$ times the one-step value. This gives a spectral gap for sitewise radial functions. Apply it to $\sqrt g$, use $\int g=1$ and $(\sqrt a-\sqrt b)^2\le(a-b)^2/(a+b)$, then restore the rate factor $\sqrt{S_B}$ by scaling. Radiality ensures that the lifted swaps give exactly the energy form.
\end{proof}

\subsection{A marginal entropy inequality}
Use $I_0=[l+1,r]$ for an interval of sites. Each end either touches a bath or has a piston on the inside of its cut. Call the latter cuts free. Let $f$ be the Lebesgue density of $Z_{I_0}$. At a free cut $i$, write $a$ for the piston velocity, $z$ for the incoming ball component, and $\xi$ for all other velocities in $I_0$. With $q_\xi$ the conditional density of $a$,
\[
 L_i=\Delta_i\log f=\log\frac{q_\xi(z)}{q_\xi(a)},\qquad
 a^2-z^2=\delta_i d_i,\qquad
 \delta_i=\begin{cases}1&\text{right cut},\\-1&\text{left cut}.\end{cases}
\]
The transfer $d_i$ here and below is evaluated on the variables of the flow in question. Denote the projection of an internal flow by $\Ft_{i,I_0}$.

\begin{lemma}\label{lem:interval}
For $0<\eta<1/2$,
\begin{equation}\label{eq:int}
\begin{split}
 (1-\eta)\sum_{l<i<r} I(\Ft_{i,I_0})
 &\le \sum_{i\ {\rm free}}\int L_i\,d\Fh_i
 -\ind_{\{l=0\}}J_n/\theta_L\\
 &\quad+\ind_{\{r=n\}}J_n/\theta_R+C_\eta n\sigma .
\end{split}
\end{equation}
\end{lemma}
\begin{proof}
The convolution upper bound and a lower bound obtained by restricting the old state to a bounded set of positive probability imply $|\log f(v)|\le C_n(1+|v|^2)$. Apply \eqref{eq:smooth} to $\log f$. For an internal bond put $P=f(v)$, $P'=f(v')$. At a bath multiply by the density of the fresh noisy vector, interchanging old and new in $P'$. The reference is Lebesgue measure on all the displayed variables. With $w_0$ the full symmetric rate, the actual densities are $P(w_0+b)$ and $P'(w_0+b')$ where the errors are conditional means of rate differences. For $k=1,2$,
\[
 \int P|b|^k+\int P'|b'|^k\le C\sigma^k .
\]
The negative increment of $\log f$ is $\log(P/P')$ plus, at a bath, the energy gained by the chain divided by $\theta_a$. In the true noisy flow the extra noise energies cancel in mean.

Pair the two orientations on $P\ge P'$ with half weight for ties. Write $v_0=\log(P/P')$. The ideal contribution $v_0(P-P')w_0$ dominates $2w_0(P-P')^2/(P+P')$, which accounts for both directions of $I$. For $v_0\le1$ the integrated error is $O(\sigma)$. For $v_0>1$ the reverse error is also $O(\sigma)$ by $P'v_0^2\le CP$ and Cauchy--Schwarz. If $|b|\le\eta(1-e^{-1})w_0$, the forward error costs at most $\eta$ times the ideal term. Otherwise drop the actual nonnegative forward term. The lost target $2Pw_0$ and the reverse ideal term $P'w_0v_0$ are bounded by $C_\eta P|b|$. Sum these estimates, discarding the nonnegative bath discriminations, to obtain \eqref{eq:int}.
\end{proof}

\subsection{A one-sided logarithmic tail}
Let $M_i=1+m_i+m_{i+1}$ at a bulk bond and let $[v]_b=\max(-b,\min(v,b))$.
\begin{lemma}\label{lem:tail}
Uniformly in the length of the conditioning interval, for $b\ge0$,
\begin{equation}\label{eq:tail}
 \int (L_i-[L_i]_b)\,d\Fh_i
 \le C e^{-cb}\sqrt{M_iD_i}+C\log(en)(D_i+\sigma)+Cn^{-10}.
\end{equation}
\end{lemma}
\begin{proof}
The key preliminary bound for $s\ge0$ is
\begin{equation}\label{eq:layer}
 \Fh_i(L_i>s)\le C M_i e^{-cs}+C(D_i+\sigma).
\end{equation}
First use the ideal flow. Let $r_0$ be the outside ball speed and $S=a^2+r_0^2$. Under the uniform two-site sphere the probability that $|a|$ or $r_0$ is below $\delta\sqrt S$ is at most $C\delta$ for $0<\delta<1/4$. Since the rate is at most $C\sqrt S$, the inequality $g\le 2+2(\sqrt g-1)^2$ and Lemma~\ref{lem:shell} bound the flow of this event by $C\delta M_i+C(D_i+\sigma)$.

Given $(\xi,a,r_0)$ the unweighted density of $z$ is $1/(\pi\sqrt{r_0^2-z^2})$ on $|z|<r_0$. Removing $|z|<\delta r_0$ and $|z|>(1-\delta)r_0$ costs at most $C\sqrt\delta M_i$. On the remaining set $|z|\ge\delta^2|a|$ and the rate-weighted density is at most $C\delta^{-2}$ independently of $r_0$. On $L_i>s$ use $q_\xi(a)<e^{-s}q_\xi(z)$ and integrate out the conditional law of $r_0$. Given $\xi$, the bound becomes
\[
 C\delta^{-2}e^{-s}\int da\int_{|z|\ge\delta^2|a|}q_\xi(z)\,dz
 \le C\delta^{-4}e^{-s}\int |z|q_\xi(z)\,dz .
\]
Average and take $\delta=e^{-s/10}/8$. Equation~\eqref{eq:smooth} gives \eqref{eq:layer}.

For the extreme tail, $q_\xi\le C/\sigma$ by independent convolution at the piston. Splitting at $|a|=e^{v/2}$ gives
\[
 \Prob\{q_\xi(a)<e^{-v}\}\le (2+\E|a|)e^{-v/2},\qquad v\ge0 .
\]
The coarse estimate $\|H_0\|_{5/2}\le Cn^4$ proved independently in Appendix~\ref{app:moment} bounds the second moment of the old rate by $C(1+n^4)$. Taking $v=s-\log(C/\sigma)$ and applying Cauchy--Schwarz gives $\Fh_i(L_i>s)\le Cn^{20}e^{-s/4}$ for $v\ge0$. For sufficiently large fixed $B$, the integral above $B\log(en)$ is at most $Cn^{-10}$.

Finally set $F=\Fh_i$. The excess in \eqref{eq:tail} is antisymmetric. On the positive half keep only the positive flow difference. Its layer at $s$ is bounded by
\[
 \int_{\{L_i>s\}}(dF-dF^*)_+
 \le\sqrt{2D_i F(L_i>s)}
 \le C\sqrt{D_i M_i}e^{-cs/2}+C(D_i+\sigma).
\]
Integration from $b$ up to $B\log(en)$ and the extreme-tail bound prove the claim. This use of the sign keeps the logarithm off the square-root term.
\end{proof}

\subsection{Two-sided current bounds}
Put $m_*=1/\sqrt\pi$, $m_0=m_*\sqrt{T_L}$ and $m_{n+1}=m_*\sqrt{T_R}$. Define the bounded antisymmetric bulk field
\begin{equation}\label{eq:V}
 V_i=\epsilon_i(\sqrt y-\sqrt p)/w ,
\end{equation}
with value zero at zero rate. Its rate integral divided by $\pi$ has expectation $m_i-m_{i+1}$, and its quadratic cost is at most $C(m_i+m_{i+1})$. At a bath use the oriented difference of the corresponding $h_i$ values divided by the rate factor. The same estimates apply. By \eqref{eq:entropy},
\[
 |\sqrt{m_i}-\sqrt{m_{i+1}}|\le C\sqrt{D_i},\qquad
 m_i\le C\left(1+\left(\sum_{j<i}\sqrt{D_j}\right)^2\right).
\]
Hence $D\ge c/n$ and
\begin{equation}\label{eq:hardy}
 \sum_{i=k}^{n-1}\frac{M_i}{i^2}\le C(k^{-1}+D).
\end{equation}
For the latter use $(\sum_{j\le i}a_j)^2\le C\sqrt i\sum_{j\le i}\sqrt j\,a_j^2$ with $a_j=\sqrt{D_{j-1}}$ and interchange sums.

Apply \eqref{eq:int} to $[1,i]$ for even $i<n$ and use \eqref{eq:tail} at $b=0$. Sum with weights $1/i$ for $i\ge k=\lceil\zeta n\rceil$ with $0<\zeta<1/8$. By \eqref{eq:hardy},
\[
 \frac{J_n}{\theta_L}\sum_{\substack{k\le i<n\\ i\ {\rm even}}}\frac1i
 \le C\sqrt{D(k^{-1}+D)}
       + C\frac{\log(en)}k D+O_\zeta(n^{-8}) .
\]
The sum tends to $\tfrac12\log(1/\zeta)$. Use $D=\Delta\beta J_n$, first choosing $\zeta$ small enough to absorb $CD$, then taking $n$ large enough to absorb the logarithmic term. The remaining inequality $J_n\le C_\zeta\sqrt{J_n/n}+O_\zeta(n^{-8})$ proves
\begin{equation}\label{eq:scale}
 c/n\le J_n\le C/n,\qquad
 \sup_{n,i}m_i<\infty,\qquad \sum_i I(\Ft_i)\le C/n .
\end{equation}

\section{Identification of the stationary flux}\label{sec:macro}

Take a subsequence on which $nJ_n\to j>0$. Interpolate the values $m_i/m_*$ at $i/(n+1)$, including the two bath values. By \eqref{eq:scale} and the bound on differences of $\sqrt{m_i}$, the interpolants have a common $1/2$-H\"older bound. Take a further subsequence converging uniformly to $M$, with $M(0)=\sqrt{T_L}$ and $M(1)=\sqrt{T_R}$. We initially allow $M$ to vanish in the interior.

\subsection{Homogeneous tests}
Lemma~\ref{lem:shell}, Cauchy--Schwarz and $\E_\lambda\sqrt{S_B}\le C_{|B|}$ imply for each fixed length, uniformly in the position,
\begin{equation}\label{eq:replace}
 \int\sqrt{S_B}\,|d\lambda-d\lambda^B|=o(1).
\end{equation}
If $f$ is homogeneous of degree $1/2$ in the energies (or of degree one in the velocities) and bounded on the unit sphere, then for $i\in B$
\begin{equation}\label{eq:half}
 \E_\lambda f(Z_B)=M(i/n)\E_{\gamma_1} f+o(1).
\end{equation}
Indeed after \eqref{eq:replace} the only unknown factor is the expectation of the radius. It is determined by the absolute first component at $i$, whose mean differs from $m_i$ by $O(\sigma)$. The error is uniform over a fixed bound on the sphere. We use the lifted Gaussian interpretation of $\gamma_1$ for velocity functions.

For a bounded local antisymmetric energy field $U$ invariant under common scaling of both configurations, and a continuous spatial weight $a$, put
\[
 \Lambda_n(aU)=\sum_i a(i/n)\int U_i\,d\Ft_i ,
\]
omitting incomplete translates. Equations \eqref{eq:entropy}, \eqref{eq:scale} and \eqref{eq:half} give
\begin{align}
 |\Lambda_n(aU)|^2&\le\frac Cn\sum_i a(i/n)^2\int U_i^2\,d\Ft_i,\nonumber\\
 \frac1n\sum_i a(i/n)^2\int U_i^2\,d\Ft_i
 &\longrightarrow 2\int_0^1a^2 M\|U\|_1^2\,du .\label{eq:pair}
\end{align}
The factor two comes from \eqref{eq:var} and the frequency of each parity. These statements extend to finite sums by polarization.

Such degree-zero fields are dense in the unit-temperature space. For a continuous bounded local field $W$, divide all input energies by the temperature estimate $\vartheta$ of a distant disjoint block of $k$ complete cells (total energy divided by total shape). The block is unchanged by the jump and $\vartheta\to1$ in probability under the equilibrium edge measure. Assign zero when the denominator vanishes. Dominated convergence in the edge norm, followed by density of continuous cylinder functions and antisymmetrization, proves the assertion. Continuity away from zero total energy can be retained by adding a small positive multiple of the full window energy to the denominator and sending that multiple to zero for each fixed window.

By diagonal extraction on a countable dense family and the Riesz representation theorem, for a field $h_u$ we have
\begin{equation}\label{eq:riesz}
 \Lambda_n(aU)\longrightarrow\int_0^1 a M(h_u,U)_1\,du,\qquad
 \int_0^1 M\|h_u\|_1^2\,du<\infty .
\end{equation}
The bound \eqref{eq:pair} extends convergence to each fixed test of the stated class.

\subsection{The direction of the limiting field}
Appendix~\ref{app:closed} proves the following characterization. If a translation-covariant field annihilates all divergence-free tests on every finite block and is orthogonal to $\G$, it belongs to $\operatorname{span}\{R\}$. Here divergence-free means that the sum of rate integrals of the internal fields vanishes at each configuration.

For a degree-zero block test of this kind sum over two-site translates, using one spatial weight for the entire block. The sum vanishes under the ideal flow. Moving the weight to the individual bonds costs $o(1)$ by \eqref{eq:pair} and uniform continuity. Terms in a bounded number of incomplete translates are $o(1)$ by \eqref{eq:scale}. General continuous block tests can be normalized by a common remote temperature as above. Put zero fields on the intervening and remote bonds. The common homogeneity of all bulk rates preserves zero divergence. By the density argument in Appendix~\ref{app:closed}, this proves the first condition for $M\,du$-almost every $u$.

For bounded local degree-zero $g$, apply stationarity in \eqref{eq:smooth} to the weighted sum of its translates, with weights supported away from the baths. Each jump affects a fixed number of summands, so replacing the actual flows costs $O_g(n\sigma)$. Moving weights as before gives $h_u\perp Dg$. For continuous bounded $g$ normalize by a distant block. Apart from the translates affecting the arguments of $g$ directly, only the two ends of the temperature block can change its sum. At each representative bond there are at most two extra translates. Their increments go to zero in the edge norm since the pre- and post-jump estimates both tend to one, and $g$ can first be taken smooth with compact support. Approximation on fixed supports finishes the argument. Countable dense families suffice for both orthogonality conditions.

Consequently $h_u=c(u)R$. To check strict positivity of $K$, observe that $V$ in \eqref{eq:V} is orthogonal to $\G$. Indeed reversibility moves each jump difference onto the outgoing integral of $V$, which is $\pi$ times a difference of adjacent single-component means. Summing translates telescopes, and the two distant boundary terms cancel by independence and identical component means. At unit temperature the exchanged squares are independent with common law $\gamma_{1/2,1}$. Hence
\[
 (R,V)_1=(d,V)_1=\pi\Cov_{\gamma_{1/2,1}}(x,\sqrt x)=\pi m_*/2>0.
\]
Finiteness follows from the gamma moments. Define
\begin{equation}\label{eq:se}
 s=M(h_u,d)_1,\qquad e=M\|h_u\|_1^2=s^2/(KM)
\end{equation}
with both values zero on $\{M=0\}$. Then $s\in L^2$ and $e\in L^1$. Taking $g$ equal to the energy at one odd site in the gradient orthogonality (by truncation) shows that the two parities contribute equally to $(h_u,d)_1$. For smooth compactly supported $a$ a summation by parts gives
\begin{equation}\label{eq:relation}
 \frac{\pi m_*}{2K}\int a s
 =\lim_n\Lambda_n(aV)=\pi m_*\int a'M,\qquad s=-2KM'.
\end{equation}
Thus $M$ is absolutely continuous. The pairing with $d$ occurs at unit temperature only.

\subsection{Replacing the logarithm at a cut}\label{sec:log}
For a free cut take a window $B$ with $2m$ sites on each side, the inside half contained in $I_0$. Put $S=S_B$, $\vartheta=S/A_B$. We claim for every fixed $b<\infty$ that
\begin{equation}\label{eq:log}
 \lim_{m\to\infty}\limsup_{n\to\infty}
 \sup_{I_0,i}\int\left|[L_i]_b-\delta_i[d_i/\vartheta]_b\right|^2\,d\Ft_i=0 ,
\end{equation}
where the supremum uses only admissible windows. The conditioning variable $\xi$ can include a growing number of coordinates.

Let $B_-$ be the inside half without the piston, and set $S_-=S_{B_-}$, $A_-=A_{B_-}$ and $\vartheta_-=S_-/A_-$. These quantities are $\xi$-measurable. In the same successive limits, uniformly in the cut,
\begin{equation}\label{eq:cond}
 \E_\lambda\left[\sqrt{S_-/A_B}\,\|q_\xi-g_{\vartheta_-}\|_{L^1(\R)}\right]\longrightarrow0 .
\end{equation}
Indeed, writing $\bar q_\xi$ for the conditional density under $\lambda^B$, the weighted distance from $q_\xi$ to $\bar q_\xi$ is at most $2\int\sqrt{S/A_B}|d\lambda-d\lambda^B|$ by the joint and marginal triangle inequalities. This vanishes for fixed $m$ by \eqref{eq:replace}. Transfer the remaining bounded distance to $\lambda^B$ with the same type of error.

Under that law, conditional on $S$, the exterior and the observed coordinates in $B_-$, the remaining $k=2(A_B-A_-)$ coordinates are uniform on a sphere of radius $\sqrt{S-S_-}$. After standardization one coordinate has density
\[
 \frac{\Gamma(k/2)}{\sqrt{k\pi}\Gamma((k-1)/2)}
 (1-v^2/k)_+^{(k-3)/2}.
\]
It converges in $L^1$ to the standard normal by pointwise convergence and normalization. Also $S_-/S$ has law $\mathrm{Beta}(A_-,A_B-A_-)$. Both $\vartheta_-/\vartheta$ and $(S-S_-)/((A_B-A_-)\vartheta)$ tend to one in probability under the angular law. The $L^1$ distance of two centered Gaussian densities depends continuously on their variance ratio near one. The upper limit in $n$ of $\E_{\lambda^B}\sqrt{\vartheta}$ is bounded independently of $m$ by \eqref{eq:replace} applied to one absolute component, whose spherical mean is $\sqrt\vartheta$ times a constant tending to $m_*$. Independence of radius and resampled direction, followed by convexity under mixing, proves \eqref{eq:cond}.

For any $\eta>0$ the $q_\xi$-mass on which $|\log(q_\xi/g_{\vartheta_-})|>\eta$ is at most $\|q_\xi-g_{\vartheta_-}\|_1/(1-e^{-\eta})$. This controls the error at $a$ under the weighted law in \eqref{eq:cond}. The weight may be replaced by $\sqrt\vartheta$ since $S_-/S<1/4$ has vanishing weighted mass by the beta estimate and \eqref{eq:replace}. For the error at $z$ transfer the event to $\lambda^B$, exchange $a,z$ there and transfer back. The same function $q_\xi$ is used throughout, since the exchange leaves $\xi,S$ fixed.

The ratio $\max(|a|,|z|)/\sqrt\vartheta$ is bounded by $\sqrt{A_B}$ at fixed $m$ and has uniformly bounded second moment on the resampled sphere. Thus \eqref{eq:replace} followed by Cauchy--Schwarz transfers the small exceptional sets to $\Ft_i$. The same spherical moment bounds give tightness of $(a^2+z^2)/\vartheta$ under this flow, and $\vartheta_-/\vartheta\to1$. The Gaussian log ratio equals $(a^2-z^2)/\vartheta_-$. Clipping now proves \eqref{eq:log}.

\subsection{Averaging and entropy production}
Choose a free cut in a fixed interior interval with probability proportional to $a(i/n)$ on its required parity, where $a$ is continuous, nonnegative, compactly supported there and $\int a=1$. The other end is a bath or a cut chosen independently in a disjoint interval at positive distance. Write $\E_c$ for this averaging, with $np_{n,i}=2a(i/n)+o(1)$ uniformly. By \eqref{eq:tail} and \eqref{eq:scale}, after multiplication by $n$ and averaging, the upper error of clipping is at most $C_a e^{-cb}+o(1)$. Replacing the clipped flow by the ideal one costs $O_b(n\sigma)$. For the difference $W_i$ of the two clipped terms in \eqref{eq:log}, antisymmetry gives
\[
 n\E_c\left|\int W_i\,d\Ft_i\right|
 \le C_a\left(n\sum_i I(\Ft_i)\right)^{1/2}
       \left(\sup_{I_0,i}\int W_i^2\,d\Ft_i\right)^{1/2}.
\]
For fixed $m,b$ the replacement is a bounded local degree-zero field. In the unit-temperature edge norm $[d_i/\vartheta]_b\to[d_i]_b$ as $m\to\infty$, then $[d_i]_b\to d_i$ as $b\to\infty$. Apply \eqref{eq:riesz} first. The equal parity contributions cancel the factor two in the sampling probabilities, giving
\begin{equation}\label{eq:cut}
 \limsup_n n\E_c\int L_i\,d\Fh_i\le\delta_i\int a s .
\end{equation}

Let $G$ be open with closure inside the common interior of all sampled intervals in macroscopic coordinates. Use a finite sum $U$ of degree-zero local fields with position weights supported in $G$. Testing the quadratic dual formula for $I$ with $U_i/(2n)$ gives
\[
 n\sum_{l<i<r}I(\Ft_{i,I_0})\ge
 2\sum_i\int U_i\,d\Ft_i-\frac1{2n}\sum_i\int U_i^2\,d\Ft_i .
\]
Indeed $U_i$ is measurable in the projected variables for all large $n$. The right side is independent of the sampled ends. By \eqref{eq:pair} and \eqref{eq:riesz} its limit is $\int_G M(2(h_u,U)_1-\|U\|_1^2)\,du$. Taking the supremum yields
\begin{equation}\label{eq:low}
 \liminf_n n\E_c\sum_{l<i<r}I(\Ft_{i,I_0})\ge\int_G e .
\end{equation}

\subsection{The boundary values force equality}
Take two interior Lebesgue points $x<y$ of $s$. Average \eqref{eq:int} near these points and multiply by $n$. Use \eqref{eq:cut} and \eqref{eq:low} with the weights fixed, then let $\eta\downarrow0$, shrink their supports to the points and exhaust the intervening open interval by $G$. The same argument with one end at a bath gives the two boundary inequalities. Together these yield
\begin{equation}\label{eq:three}
 \begin{aligned}
 s(y)-s(x)&\ge\int_x^y e(u)\,du,\\
 s(y)-j/T_L&\ge\int_0^y e(u)\,du,\qquad
 j/T_R-s(x)\ge\int_x^1 e(u)\,du .
 \end{aligned}
\end{equation}
There is a monotone representative with $ds\ge e\,du$ and $0<j/T_L\le s\le j/T_R$. Equation~\eqref{eq:relation} makes $M$ decreasing, so $M\ge\sqrt{T_R}$. For the bounded variation function $P_*=M^2s$, \eqref{eq:se} gives
\[
 dP_*=M^2\,ds+2MM's\,du\ge (Ms^2/K-Ms^2/K)\,du=0 .
\]
But $P_*(0+)\ge j$ and $P_*(1-)\le j$. Thus $M^2s=j$ and
\[
 j=-2K M^2 M'=-\tfrac{2K}{3}(M^3)' .
\]
The endpoints now give \eqref{eq:main}--\eqref{eq:temp} and $M=\sqrt{T_*}$. All subsequences have the same limits. In particular $ds=e\,du$ and $\int e=j\Delta\beta$.

\section{Local equilibrium and empirical energy}\label{sec:local}

\subsection{Equality in the quadratic estimate}
Write $\mathcal A_i=\Ft_i+\Ft_i^*$ and $\rho_i=d(\Ft_i-\Ft_i^*)/d\mathcal A_i$. On the subsequence of Section~\ref{sec:macro}, \eqref{eq:entropy} and \eqref{eq:smooth} imply
\[
 \limsup_n n\sum_i I(\Ft_i)\le j\Delta\beta=\int e .
\]
Extend degree-zero test fields by zero at the baths and incomplete translates. Expanding a square with \eqref{eq:pair} and \eqref{eq:riesz} gives
\begin{equation}\label{eq:sat}
 \limsup_n n\sum_i\int(\rho_i-U_i/(2n))^2\,d\mathcal A_i
 \le \int_0^1 M\|h_u-U\|_1^2\,du .
\end{equation}
For any antisymmetric fields $W_i$ with $n^{-1}\sum_i\int W_i^2\,d\Ft_i\le C$, the upper limit of the absolute difference between
\begin{equation}\label{eq:replaceW}
 \sum_i\int W_i\,d\Ft_i\qquad\text{and}\qquad
 \frac1{2n}\sum_i\int W_iU_i\,d\Ft_i
\end{equation}
is bounded by $C'\|h-U\|_{L^2(M\,du)}$. This follows by writing the first term as $\tfrac12\sum_i\int W_i\rho_i\,d\mathcal A_i$. We use $U=c(u)U^{(k)}$ where
\[
 c=\frac{s}{KM}=-T_*'/T_* ,\qquad U^{(k)}\to R
\]
in the unit-temperature edge norm. Take the approximants bounded, local, homogeneous of degree zero and continuous on positive window energy as in Section~\ref{sec:macro}.

\subsection{Possible local limits}
The first absolute velocity bound gives tightness of every fixed window. Enlarge a given sequence of windows into the chain, fixing parity and extracting a diagonal subsequence for each finite enlargement. On each enlarged block, \eqref{eq:replace} away from $S_B=0$ implies that the limiting direction conditional on positive total energy is uniform. At zero energy all coordinates vanish. In these limiting laws the variables $S_B/A_B$ are tight as the block grows. Indeed an absolute component has bounded mean by Fatou and its spherical average is $\sqrt{S_B/A_B}$ times a uniformly positive constant. Along a further sequence of block sizes let $S_B/A_B$ tend in law to a probability $\omega$ on $[0,\infty)$. The Gaussian representation of the uniform direction, or the coordinate density in Section~\ref{sec:log}, shows that the original fixed window has limiting law
\[
 \int\gamma_T\,\omega(dT),\qquad \int\sqrt T\,\omega(dT)\le C .
\]
The same mixing measure applies to all sites in that fixed window.

\subsection{Identification by a single component}
For $t>0$ put $f(x)=e^{-tx}$. Let $F_j(t)$ and $B_j(t)$ be the expectations of $f(x)$ and $xf'(x)$ for the square $x$ of one component of $Z_j$. Use the bulk field
\[
 V_{f,i}=\epsilon_i(f(y)-f(p))/w .
\]
It is bounded since the numerator is $O(w^2)$ near zero. Its rate integral has expectation $\pi(F_i-F_{i+1})$. At either bath take the oriented difference of the sitewise direction averages of $f$ times $\pi$ divided by the rate factor. This supplies the noisy bath values at sites $0,n+1$. The same construction works for $xf'(x)$. By \eqref{eq:smooth}, \eqref{eq:scale} and Cauchy--Schwarz, the interpolants of both families are equicontinuous in position. On compact subintervals of $t>0$ the needed $t$ derivatives are uniformly bounded. Along a further subsequence obtain continuous limits $F(u,t)$ and $B(u,t)=t\partial_tF(u,t)$.

Take $W_i=a(i/n)V_{f,i}$ in \eqref{eq:replaceW} for a smooth interior weight $a$. The first quantity tends to $\pi\int a' F$. For the second, group adjacent opposite parities. At fixed $k$ the rate integral of $V_f U^{(k)}$ is bounded because $w$ cancels. It is continuous after angular averaging, including at zero total energy by the vanishing numerator. For any sequence of such pairs with converging location $u$, extract a common local limit on their combined window. The sum of the two expectations divided by four converges to
\[
 \int_{T>0}\sqrt T\, (U^{(k)},V_f(T\,\cdot))_1\,\omega(dT),
\]
where the argument scales both energy configurations. The error of replacing $U^{(k)}$ by $R$ is at most $C_f\|U^{(k)}-R\|_1$ since $V_f$ is bounded and the mixing measures have a common square-root moment bound. Telescoping as for \eqref{eq:V} and gamma integration by parts yield for $X\sim\gamma_{1/2,1}$
\[
 \sqrt T (R,V_f(T\,\cdot))_1
 =\sqrt T (d,V_f(T\,\cdot))_1
 =\pi\Cov(X,f(TX))=\pi\E[TX f'(TX)] .
\]
The mixture gives $\pi B(u,t)$, including the zero mass contribution at $T=0$. The error bound holds for every sequence of interior pairs, hence uniformly on the support of $a$ in upper limit. Riemann summation and $k\to\infty$ in \eqref{eq:replaceW} give
\[
 \int a'F=\int ac\,t\partial_tF,\qquad
 \partial_u F=(T_*'/T_*)\,t\partial_t F .
\]
The right side is continuous, so the distributional identity gives a classical derivative. Along curves of constant $tT_*(u)$ the function is constant. With $F(0,t)=(1+tT_L)^{-1/2}$ this gives $F(u,t)=(1+tT_*(u))^{-1/2}$.

The identified limiting component square is gamma with scale $T_*(u)$. Taking its first two moments in the mixture by Tonelli gives $\int T\,d\omega=T_*(u)$ and $\int T^2\,d\omega=T_*(u)^2$. Thus the mixing measure is a point mass. These are moments of the limiting distribution itself. The vanishing noise transfers the fixed-window conclusion to the original chain.

\subsection{Controlling rare concentrations of energy}
For the noisy state put
\[
 A=\sum_i X_i^{5/2},\quad Y=nA/H^2,\quad
 W=n^{-1}\sum_i\sqrt{X_i},\quad
 P_i=\sum_{j\le i}X_j-iH/n .
\]
Use value zero for ratios at $H=0$. A bulk jump changes $P_i$ to $P_i-d_i$. With $h(x)=x^{3/2}$ define two fields by
\[
 U_i=\frac{P_i-d_i/2}{H^2}\frac{\epsilon_i(h(y)-h(p))}{\pi w},\qquad
 V_i'=\frac{p+y}{H^2}\frac{h(p)-h(y)}{\pi w}.
\]
Use the first field on every bulk bond and the second only on the left bond of each piston. Both are antisymmetric. Since the absolute midpoint prefix and $p+y$ are at most $H$, their total squared costs are bounded by $C\E_\lambda(A/H^2)$.

For clarity, in the rate integral of the first field summation by parts gives the prefix contribution
\[
 H^{-2}\sum_j (X_j-H/n)\bar h_j(X_j),
 \qquad \bar h_j(x)=
 \begin{cases}\int h(xu)\,\nu(du)&j\text{ odd},\\ h(x)&j\text{ even}.\end{cases}
\]
The correction subtracts $\E_\nu[(y-p)(h(y)-h(p))]/(2H^2)$ per edge. Discarding the resulting positive cross terms, the pure piston powers have nonnegative net coefficient. At a ball at least $b^{5/2}\E_\nu[(1-u)u^{3/2}]/H^2$ remains. On the left bond of each piston the second rate integral is bounded below by $(cp^{5/2}-Cb^{5/2})/H^2$, by separating $y\le p/2$ from its complement. Add a sufficiently small positive multiple of this field. Antisymmetric Cauchy--Schwarz gives
\[
 \E_\lambda[A/H^2]\le
 C\sqrt{\Big(\sum_{i=1}^{n-1} I(\Ft_i)\Big)\E_\lambda[A/H^2]}
 +C\E_\lambda\left[\frac1{nH}\sum_j X_j^{3/2}\right].
\]
All pairings are integrable for fixed $n$ since $A/H^2\le\sqrt H$. Young's inequality applied to $(H/n)X_j^{3/2}$ gives $\sum_j X_j^{3/2}/H\le\delta Y+C_\delta\sqrt{H/n}$. Also
\[
 H/n\le W^{3/4}(A/n)^{1/4},\qquad
 \sqrt{H/n}\le W^{3/4}Y^{1/4}\le\delta'Y+C_{\delta'}W .
\]
Multiply the preceding expectation bound by $n$, use \eqref{eq:scale} and absorb the small multiples successively. Since $\E_\lambda W\le C$, this proves
\begin{equation}\label{eq:emp}
 \sup_n \E_\lambda(Y+\sqrt{H/n})<\infty .
\end{equation}

On $H\le Mn$ the average energy above $L$ is bounded by $L^{-3/2}A/n\le M^2 L^{-3/2}Y$. Thus
\[
 \Prob_\lambda\left(n^{-1}\sum_j X_j\ind_{\{X_j>L\}}>\eta\right)
 \le C M^{-1/2}+\frac{CM^2}{\eta L^{3/2}} .
\]
For $X_j\wedge L$ group sites into blocks of $k$ complete cells. Replace a continuous position weight by one value per block. At fixed $k,L$ local convergence bounds the limiting mean absolute error of a block average from its local equilibrium mean by $CL/\sqrt k$, by independence under that limiting law. This holds uniformly over blocks by subsequence extraction. Summing by the triangle inequality needs no independence between blocks. Let $k\to\infty$, then remove the truncation by taking $L\to\infty$ and finally $M\to\infty$. The average of the two equilibrium means is $3T_*/4$. The coupling gives $\E\sum_j|X_j-x_j|/n\le C(\sigma+\sigma^2)$ by \eqref{eq:scale}. This proves the empirical assertion and completes Theorem~\ref{thm:main}.

\section{The billiard and its collision flux}\label{sec:mech}

\subsection{Geometry and initial law}
We use the geometry of \cite{ball}. Fix $1/2<\rho<1/\sqrt2$, put $\lambda_0=\sqrt{4\rho^2-1}$ and $\ell=\lambda_0+2\eps$. The ball cell $D$ of area $A_0$ is the central region of the unit square centered at the origin after removal of disks of radius $\rho$ centered at its four corners. Consecutive cell centers are one unit apart horizontally. A piston moves in a segment of length $\ell$ centered at the interface of consecutive cells. At the last piston use the same stroke with no ball beyond it. Keep all fixed reflecting walls. Each unit-mass ball on the left of a piston satisfies $x\le X$ in horizontal position, with the opposite inequality for a ball on its right. At equality the horizontal velocities are exchanged. This is an orthogonal reflection in configuration space. The ball's vertical velocity is unchanged.

Initial positions are uniform on the legal configuration space. Independently, the initial physical velocities $v_i$ have independent laws $N(0,T_i^0 I_{r_i})$, with arbitrary fixed $0<T_i^0<\infty$. The energies are $|v_i|^2/2$. In slow time $t=c_\eps s$, where $s$ is physical time, the baths act by \eqref{eq:bath} with independent uniform new directions, leaving positions fixed. The physical bath rates thus contain $c_\eps$. The free extension omits ball--piston exclusions and retains all fixed walls. An inward crossing enters the forbidden side on this extension. Up to its first crossing a legal trajectory agrees with the mechanical one in the absence of refreshes.

For completeness the finite-time billiard flow is defined almost everywhere. At bounded speed stop after $m$ reflections. Backtracking from a regular incoming face and time gives the normal flux volume element. At fixed incoming data and time there is at most one regular past, so the integral of the truncated count against phase volume is bounded by time times total face flux independently of $m$. A first grazing or multiple hit has null preimage. Indeed, its incidence data and time have dimension strictly below phase dimension and backward flight through any fixed finite regular history is smooth on countably many local charts. The same reasoning applies to tangencies and simultaneous events on transparent counting planes. Letting $m$ increase excludes finite-time accumulation on a set of positive volume. Reversal and the same change of variables give volume preservation. These arguments apply between successive prescribed translations as well. The bath construction below excludes accumulation of refreshes.

\subsection{The time unit}
The right tip of a centered cell is $x_*=(1-\lambda_0)/2$. At inward depth $r$ the width is
\[
 1-2\sqrt{\rho^2-(\lambda_0/2+r)^2}=2\lambda_0 r+O(r^2).
\]
The contact cap $C_\eps=D\cap\{x\ge x_*-\eps\}$ and its reflection have area
\begin{equation}\label{eq:clock}
 a_\eps=\lambda_0\eps^2+O(\eps^3),\qquad
 c_\eps=\frac{\sqrt2\,a_\eps}{2\pi A_0\ell}
       \sim\frac{\eps^2}{\sqrt2\,\pi A_0}.
\end{equation}
Under free uniform positions and directions, $y=b\cos^2\theta$ is the horizontal ball energy. Conditional on $y$, the signs of the two horizontal velocities are independent and fair. The positive relative speed gives the incoming flux. Since
\[
 \sum_{\tau,\sigma=\pm1}(\tau\sqrt y-\sigma\sqrt p)_+
 =2\max(\sqrt y,\sqrt p),
\]
the marked physical flux is $c_\eps\int Q(b,p;du)f(bu)$ for any bounded mark $f$. For $b>0$, in the $y$ coordinate the kernel is
\[
 \frac{\max(\sqrt p,\sqrt y)}{\sqrt{y(b-y)}}\ind_{\{0<y<b\}}\,dy .
\]
At $b=0$ the pushforward of \eqref{eq:Q} is $\pi\sqrt p\,\delta_0$. A violation of a constraint also requires a piston in an end segment of length $\eps$. Thus the free fraction of illegal positions is $O_n(\eps^3)$. The legal collision measure is bounded by a constant times the free flux after dropping the remaining constraints. Computing a mean flux alone gives no independence between successive encounters.

\subsection{Smoothing at a prescribed time}
The estimate below permits smoothing just before a free continuation even when the earlier evolution includes collisions and boundary refreshes. We prove it in Appendix~\ref{app:smooth}. Its times are physical.

\begin{pathlemma}[Smoothing across a prescribed time]\label{lem:split}
Fix the number of particles, bounds on initial speeds and on prescribed velocity increments, and bounds on the number of prescribed times and the number of increments counted with multiplicity. Let $1\le T\le C\eps^{-2}$ and $0<s<T$. Distinct prescribed times, including the split $s$ and endpoints, are separated by at least $\eps^{b_0}$ for fixed $b_0\ge0$. Combine coincident prescriptions in a fixed order. Before the split use the legal billiard, with finitely many prescribed translations of velocities at prescribed times. After the split use the free extension with transparent contact planes. An isolated ball throughout is also allowed.

After observing the past at $s$, translate the phase point by $\xi(u,w)$, with $0\le\xi\le1$. Give a path weight zero if shifted outside the fixed walls. Let $A_\xi(z_0)$ be a common observation rule evaluated on the resulting path, with no other dependence on $\xi$. Include an initial signed density supported on a fixed bounded velocity set. The rule may include past energy observations, a weight for the prescribed kicks, smooth speed cutoffs and a sum of marks over future inward crossings, or a time integral of a position envelope.

Require a global bound $|A_\xi|\le C\eps^{-b}$. On a fixed regular itinerary of $N$ events require a Lipschitz bound $C\eps^{-b}(1+N)^m$ in the maximum change of the initial state, event times and positions, and segment velocities, including both traces at prescribed times. Use this bound also across the edge of the initial velocity support, by zero extension in a fixed buffer. The constants and nonnegative exponents $b,m$ are fixed independently of any removal of near singularities.

For every $M>0$ there exists a fixed $P$ such that uniformly over these data, for $\delta=|u|+|w|\le\eps^P$,
\begin{equation}\label{eq:split}
 \left|\int A_1(z_0)\,dz_0-\int A_0(z_0)\,dz_0\right|\le C_M\eps^M .
\end{equation}
Both integrals are over the legal initial phase volume. The same bound holds after averaging translations against any smooth probability kernel supported in this ball.
\end{pathlemma}

\begin{theorem}[Rare-collision limit and ordered mean current]\label{thm:mechanical}
Under the geometry, initial law and stochastic baths of Section~\ref{sec:mech}, fix even $n$ and $0<S<\infty$. The slow-time energy process $E^\eps$ converges in law in $D([0,S],\R_+^n)$ with the $J_1$ topology to the jump process $X$ of Section~1 with initial law $\bigotimes_i\gamma_{\alpha_i,T_i^0}$. This convergence is joint with the ordered list of collision and bath events, with the marks specified in Section~\ref{sec:records}. If $\mathcal Q_i^\eps(S)$ is the signed cumulative rightward transfer through bond $i$ by physical time $S/c_\eps$, then for any $0\le i(n)\le n$,
\begin{equation}\label{eq:ordered}
 \lim_{\substack{n\to\infty\\ n\ {\rm even}}}
 \lim_{S\to\infty}\lim_{\eps\downarrow0}
 \frac nS\E\mathcal Q_{i(n)}^\eps(S)
 =\frac{2K}{3}(T_L^{3/2}-T_R^{3/2}).
\end{equation}
\end{theorem}

\section{From crossings to the jump process}\label{sec:limit}

Throughout this section $n,S$ are fixed. Dependence of constants on these parameters and on the cell is suppressed. Write $L_\eps=1+|\log\eps|$.

\subsection{Domination and counts}
Choose $\Theta$ greater than all initial and bath temperatures. Let $\pi^\eps_\Theta$ have uniform legal positions and independent Maxwellian velocities at $\Theta$. It is invariant for the flow without baths. The initial law is bounded above by a constant times this reference. With $r_a=d\gamma_{\alpha,T_a}/d\gamma_{\alpha,\Theta}$ and $m_T$ the corresponding mean square root of energy, the adjoint bath generator satisfies
\[
 B_a^*1(x)=r_a(x)(1+\sqrt x+m_\Theta)-(1+\sqrt x+m_{T_a})\le C .
\]
Kill paths above a total energy threshold. Rates are then bounded and deletion of incoming flow preserves this upper estimate. Comparison along the deterministic flow gives for $0\le t\le S$
\begin{equation}\label{eq:dom}
 \operatorname{Law}(q_t^\eps,v_t^\eps)\le C_n e^{CS}\pi^\eps_\Theta .
\end{equation}
To remove killing, on a positive bath increment the rate factor is at most $1+2\sqrt y$. The positive drift of $(1+H_0)^k$ is bounded by $C_k(1+H_0)^{k-1}$. Stopping and then passing to the limit gives finite-time moment bounds and nonexplosion.

The same density comparison bounds expected mechanical collision counts by the reference flux times the constant in \eqref{eq:dom}. On compact regular incoming sections use a tube of length $\delta$ in time immediately before incidence, divide its occupation by $\delta$, and use Fatou followed by exhaustion. Each regular incidence away from refresh times contributes in the limit. Thus the number $N(I)$ of contacts and bath jumps on a slow interval $I\subset[0,S]$ satisfies $\E N(I)\le C|I|$. Under the reference incoming and outgoing measures the cost of excluding speeds outside $[1/R,R]$ is at most $\eta_R$ per unit slow time with $\eta_R\to0$, by Gaussian tails and absolute continuity. Constants for retained speeds carry a subscript $R$.

\subsection{Visits to a cap}
For the isolated unit-speed ball denote the wall map by $F$, the normalized collision measure proportional to $\cos\phi\,dr\,d\phi$ by $\nu_D$, and the flight length by $\tau$. The four arcs have curvature $1/\rho$. Exactly two meet at each corner with interior angle $2\arctan\lambda_0>0$, and the horizon is bounded by the cell diameter. These are the simple-corner, no-cusp and bounded-horizon conditions of \cite{DST}. We use Lemma~2.7 there for the finite smooth pieces of the singularities, and Corollary~2.14 for exponential decay on the collision map. In particular, for a fixed H\"older exponent $0<\alpha<1$ and $k\ge0$,
\[
 |\nu_D(f\,g\circ F^k)-\nu_D(f)\nu_D(g)|
 \le Ce^{-ck}\|f\|_{C^\alpha}\|g\|_{C^\alpha}.
\]
The norms can be taken on the disjoint union of the collision charts. If decay is stated with an observable-dependent prefactor at a common exponential rate, applying uniform boundedness in each argument gives this norm estimate. No mixing estimate for the interacting flow is used.

A path of length $D_0$ makes at most $C(1+D_0)$ wall hits. Indeed very short flights must alternate between the two sides of a single corner. With the inward bisector horizontal the walls are $Y=\pm f(X)$ with $f(X)\ge cX$ and $f'(X)\ge c>0$ locally. The transverse component along a short connecting chord is bounded away from zero, since the sum of the two heights dominates the horizontal displacement. Each intermediate reflection in such a run reverses the transverse sign and increases the inward component by at least $c$ times the absolute transverse change. The run has bounded length in number of hits. Other flights have a positive length lower bound. A straight segment meeting the cap spends length at most $C\eps$ there and has an endpoint within $C\eps$ of the tip. To see the latter, follow the line toward decreasing depth. Either its axial component is appreciable or its transverse component carries it to a side in distance $O(\eps)$.

Write $B_\eps$ for the indicator of the corresponding short boundary arcs with all directions. Majorize by Lipschitz functions of integral $O(\eps)$ and norm $O(\eps^{-1})$. For either choice of tips this gives
\[
 \nu_D(B_\eps B_\eps'\circ F^k)
 \le C\min(\eps,\eps^2+\eps^{-2}e^{-c|k|}).
\]
Let $K_T$ count free straight flights meeting a given cap during physical time $T$, including incomplete flights. The first base point in the equilibrium suspension has bounded density $\tau/\nu_D(\tau)$. Bound visits by $B_\eps+B_\eps\circ F$ and sum lags up to and beyond a sufficiently large multiple of $L_\eps$. On the speed cutoff this yields
\begin{align}
 \E K_T&\le C_R(1+T)\eps,\nonumber\\
 \E K_T^2&\le C_R\big((1+T)\eps L_\eps+(1+T)^2\eps^2\big).\label{eq:visits}
\end{align}
With initial uniform position in the cap and uniform direction, the restricted suspension fiber has length at most $C\eps$ and the area is of order $\eps^2$. The first base density is bounded by $C\eps^{-1}(B_\eps+B_\eps\circ F)$. Consequently
\begin{equation}\label{eq:cap}
 \E_{\rm cap}K_T\le C_R(L_\eps+(1+T)\eps).
\end{equation}

\subsection{Short returns}
Until the next event extend freely from an outgoing collision. Near the right tip each ball reflection decreases its horizontal velocity and a left-end piston reflection increases the piston velocity. Thus $x-X$ is concave there. It cannot make a new inward crossing immediately after a collision or a second inward crossing following a free inward passage. Another encounter requires a fixed positive excursion. A neighboring bond sharing a particle requires crossing a fixed distance as well. For speeds in the cutoff the corresponding physical gap is at least $d_R>0$.

Here is the measure comparison used for the return estimate. With speeds restricted to $[1/R,R]$, the slow-time crossing intensity, after integration against the law in \eqref{eq:dom}, is bounded per unit slow time by
\begin{equation}\label{eq:capflux}
 C_R\,\frac{\ind_{C_\eps}(q)\,dq}{a_\eps}\,d v_{\rm ball}\,d v_{\rm piston}
       \,d\Pi_{\rm rest}.
\end{equation}
Here $q$ is the participating ball position, the piston position is fixed by contact, and $\Pi_{\rm rest}$ is the free equilibrium product on the other particles. Drop the other exclusions, bound the normal speed on the cutoff and use \eqref{eq:clock}. The same bound holds on outgoing velocities by the orthogonal exchange. We apply the cutoff to the velocities used in the subsequent free motion. The complement costs at most $\eta_R$ by the incoming and outgoing Gaussian flux bounds.

Unfold piston motion to uniform motion on a circle of length $2\ell$. For fixed initial piston position and ball path, at physical time $t\ge d_R/2$ the bounded piston speeds placing it within $C_R\eps$ of the required end form a set of length at most $C_R\eps(1+1/t)$. Indeed there are $O_R(1+t)$ periodic images, each contributing length $O_R(\eps/t)$. A flight spends at most $C_R\eps$ time in the cap, so one representative time per cap passage suffices after enlarging the end interval. On such a passage there are only boundedly many possible crossings, since only the near stop is accessible during this short interval.

Integrate the piston speed against the joint majorant \eqref{eq:capflux} before averaging the ball path. For the same pair use \eqref{eq:cap}, giving $C_R\eps(L_\eps+(1+T)\eps)$ with $T=h/c_\eps$. For a different ball sharing the piston use \eqref{eq:visits}. For the same ball and a different piston use the uniform independent initial position and sign of that piston in the majorant, giving a factor $O_R(\eps)$ per visit by \eqref{eq:cap}. Disjoint bonds use the free flux directly. The estimates are integrated ones and do not require a uniform conditional velocity law given a realized collision history.

Let $D_I(h)$ count consecutive event pairs whose first event lies in $I$ and whose gap is at most $h$ in slow time. A following bath event costs $O_R(h)$ on the cutoff. Starting at a bath event, the gain density relative to the hotter reference is bounded by a constant times $r_a(x)(1+\sqrt x+m_\Theta)$, uniformly bounded on the full state space. The subsequent free flux and frozen bath intensities therefore give the same order for a following first event. We obtain
\begin{equation}\label{eq:gaps}
 \E D_I(h)\le C |I|\{\eta_R+C_R(h+\eps L_\eps)\}.
\end{equation}
The argument also applies to free crossings and frozen bath candidates on a time block started under \eqref{eq:dom}. For a free pair on a speed cutoff, repeat the estimate from each earlier crossing for \emph{all} later same-pair crossings. Each flight permits a bounded number of passages, and the concavity argument enforces the initial delay. Equation~\eqref{eq:cap} bounds the mean number per earlier event by $C_R(S+\eps L_\eps)$. Summing over finitely many bonds by Cauchy--Schwarz gives a bounded second moment for the total free count on $[0,S]$ on the cutoff.

\subsection{A fixed-time visit estimate}
The first use of Lemma~\ref{lem:split} in the proof below concerns an isolated ball. Set $R_\eps=L_\eps^2$. For any probability density on a compact positive speed annulus with size and Lipschitz constant at most $C\eps^{-b}$ after zero extension in velocity, any fixed $D_0$, and $2R_\eps\le t\le C\eps^{-2}$, the following estimate holds uniformly
\begin{equation}\label{eq:fixed}
 \Prob\{\exists s\in[t-D_0,t+D_0]:q(s)\in C_\eps\}
 \le C_{R,D_0}\eps R_\eps+o(1).
\end{equation}
On $[t-D_0-1,t+D_0+1]$ integrate a Lipschitz envelope, equal to one within distance $C_1\eps$ of the tip and zero beyond $2C_1\eps$, with Lipschitz constant $O(\eps^{-1})$. Choose $C_1$ larger than the rescaled cap diameter. A visit then spends at least $c_R\eps$ time in the inner neighborhood by bounded speed. The indicator is bounded by $C_R/\eps$ times this integral. Use terminal time $t+D_0+1$ and split time $t-R_\eps$ in \eqref{eq:split}, allowing a larger fixed upper time constant. The scaled integral is polynomially bounded and is Lipschitz along an itinerary with polynomial loss, by integrating on corresponding segments and summing endpoint discrepancies. The density exponent is fixed before choosing the smoothing exponent. Take error $O(\eps^2)$ and average a smooth translation kernel. Convolution of the split density extended by zero, followed by restriction to the cell, gives a terminal-segment starting density $g$ with mass at most one, polynomial size and Lipschitz bounds, and speeds in a slightly enlarged positive annulus. Its suspension projection onto the first flight has density relative to $\nu_D$ given by
\[
 G(z)=C_D\int_0^\infty r\,dr\int_0^{\tau(z)}
 g(q_z+s\omega_z,r\omega_z)\,ds ,
\]
with $q_z,\omega_z$ the departure point and unit direction. Every relevant flight index is between $c_R R_\eps$ and $C_R R_\eps$ by finite horizon and the short-flight bound.

Here and below these projected functions can be approximated in $L^1(\nu_D)$ to any fixed power of $\eps$ with a polynomial Lipschitz bound. Remove strips of width $\eps^a$ along one-step singular curves, endpoints and grazing directions. For each possible target circle also remove $|\rho^2-d^2|<\eps^{2a}$, with $d$ the distance from its center to the flight line. For a fixed departure point $d$ is a constant times an absolute sine, and the removed angular length is $O(\eps^a)$ even at a turning point. Away from the strips the quadratic intersection formula has polynomial derivative bounds. Cut off to zero across smaller strips, choosing $a$ after the density exponent. The exponential correlation factor $e^{-c R_\eps}$ absorbs the resulting polynomial losses. A flight entering the enlarged tip neighborhood has one of its endpoints on an arc of length $O(\eps)$ by the same chord estimate as for the cap. Apply the correlation estimate to the majorant of the short arcs at lags $k$ and $k+1$ separately. Since $\nu_D(G)\le1$, each relevant index has probability at most $C_R\eps+O(\eps^3)$. The envelope integral per flight is at most $C_R\eps$. Summation proves \eqref{eq:fixed}.

\subsection{Piston phase averaging}
Fix a slow block length $h>0$, $T=h/c_\eps$, and a bounded Lipschitz crossing mark $f(E,y)$ on the speed cutoff. Use a local horizontal coordinate pointing from the ball toward the piston. Let $X_f$ sum the marks over free inward crossings on one bond and $\bar X_f$ average over the initial unfolded piston phase at fixed piston speed. For ball speed $r$, piston speed magnitude $w_1$ and axial ball velocity $v_x$, a full flight contributes to this average
\[
 G_\eps(z)=\frac1{2\ell r}\int_0^{\tau(z)}
 \ind_{C_\eps}(q_z+s\omega_z)\,ds
 \sum_{\sigma=\pm1}(v_x-\sigma w_1)_+ f(E,v_x^2/2).
\]
This is the length swept out in initial phase at contact, counted with multiplicity. The incomplete end flights cost $O_R(\eps)$. The sup norm, first absolute moment and second moment of $G_\eps$ are respectively $O_R(\eps),O_R(\eps^2),O_R(\eps^3)$. Smooth the cap indicator over a strip of width $\eps^a$ with integral error $O_R(\eps^a)$ by the suspension formula. Use the approximation just described, with error of order $\eps^{10}$ or smaller. Clip the approximant to the same $C_R\eps$ sup bound, so the accumulated covariance error over $O_R(\eps^{-4})$ pairs is $o(1)$. For the first $C_0 L_\eps$ lags use the second moment and for the remaining lags exponential mixing, choosing $C_0$ after the approximation exponent. For $m\le C_R\eps^{-2}$,
\[
 \Var_{\nu_D}\left(\sum_{j<m}G_\eps\circ F^j\right)
 \le C_R m\eps^3 L_\eps+o(1)=o(1).
\]
Apply this variance estimate separately to $f^+$ and $f^-$. By the ergodic theorem for $\tau$, the number of complete flights is between the integer bounds corresponding to $(1\pm\delta)Tr/\nu_D(\tau)$ with probability tending to one. The first base point has bounded density and the incomplete flights cost $O_R(\eps)$. Use the nonnegative sums at the two deterministic bounds to sandwich each contribution. For each fixed choice of speeds the suspension formula gives
\[
 \frac{Tr}{\nu_D(\tau)}\nu_D(G_\eps)
 =T c_\eps\int Q(b,p;du)f(E,bu).
\]
Indeed the ratio of the cap occupation integral to $\nu_D(\tau)$ averages uniform position and direction, and $1/(2\ell)$ averages the two piston signs at the contact coordinate. Send $\eps$ to zero and then $\delta$ to zero. The uniform second moment of $\eps K_T$ from \eqref{eq:visits} permits averaging over the speed cutoff and passing to $L^1$. Thus under the free reference
\begin{equation}\label{eq:phase}
 \bar X_f-h\int Q(b,p;du)f(E,bu)\longrightarrow0
 \quad\text{in } L^1 .
\end{equation}

\subsection{Removing the phase average}
Let $H_\eps$ be uniformly bounded and Lipschitz in the target ball's four phase coordinates with constant at most $C\eps^{-b}$. It can depend on all other variables, including the piston phase. Under the free product reference on a compact positive speed range we claim
\begin{equation}\label{eq:two}
 \E[H_\eps(X_f-\bar X_f)]\longrightarrow0 .
\end{equation}
Use smooth speed cutoffs inside slightly larger annuli. Partition the ball variables by a smooth partition of unity of diameter $O(\eps^k)$ with $k>b$ and $O(\eps^{-4k})$ pieces. Pieces of mass below $\eps^{4k+3}$ together cost $O(\eps^3(1+T))=o(1)$. The retained conditional ball densities $\mu_j$ have polynomial Lipschitz and size bounds. Replace $H_\eps$ by its value $H_j(\zeta)$ at one representative ball point per piece, where $\zeta$ denotes the remaining variables. The error vanishes by the bounded first moment of the count. For $Z=X_f-\bar X_f$ and piece weights $p_j$,
\[
 \left|\sum_j p_j\int H_j(\zeta)\mu_j(Z)\,d\zeta\right|^2
 \le C\sum_j p_j\int \mu_j(Z)^2\,d\zeta .
\]
On the right draw two conditionally independent ball paths in the same piece. They share the piston phase $\alpha$ and speed $w_1$. The history weight has disappeared before the speed integration. At fixed paths and speed, with subscripts denoting the two copies, uniform integration over $\alpha$ gives
\[
 \E_\alpha[Z_1 Z_2]
 =\E_\alpha[X_{f,1}X_{f,2}]-\bar X_{f,1}\bar X_{f,2}.
\]
Only the second term uses independent phase integrations. Both terms are subsequently integrated against the same speed density.

Use the midpoint of each cap segment as a representative time, chosen from the ball path alone. Unfold from the piston end next to this ball with period $P_0=2\ell$. If $d(s)$ is the axial distance of the ball from that end, contact requires $\alpha=\sigma d(s)-w_1s\bmod P_0$ on the branch of sign $\sigma$. Two contacts at $s,s'$ require
\[
 w_1(s-s')=\sigma d(s)-\sigma' d'(s')+jP_0,\qquad j\in\mathbb Z ,
\]
where $d'$ denotes the second path's distance function. On each inward branch the absolute Jacobian from $(s,s')$ to $(\alpha,w_1)$ is the product of the two positive sweep speeds divided by $\Delta=|s-s'|$. Indeed, on each lift the two equations have rows $(1,s)$ and $(1,s')$ in the unknowns $(\alpha,w_1)$, and a diagonal derivative in the two contact times with entries of absolute values $(v_x-\sigma w_1)_+$ and $(v'_x-\sigma' w_1)_+$ on the inward branches. Turning points and zero sweep speeds can be discarded up to a null set. Apply change of variables on the lifted phase branches and sum their multiplicities. For $\Delta>0$, if $A$ denotes the product of those speeds, marks and the piston speed density, the common-phase product and the independent-phase product give respectively
\[
 \frac1{P_0\Delta}\sum_j A(s,s',w_j),\qquad
 \frac1{P_0^2}\int A(s,s',w)\,dw .
\]
Extend $A$ by zero outside the piston speed cutoff. Its total variation as a function of $w$ is bounded independently of the two times, since the ball segments are fixed and only the two positive parts, bounded Lipschitz marks and the cutoff speed density enter. The mesh is $P_0/\Delta$. A one-dimensional Riemann sum bound gives an error at most $\operatorname{Var}_{w}(A)/(P_0\Delta)$, with variation uniformly bounded by the cutoff and Lipschitz assumptions. For representative time separation exceeding $D_0>2$, the actual separation is at least $D_0-C_R\eps$. Each pair of cap segments costs $O_R(\eps^2/D_0)$. Since $\sum p_j(\mu_j K_T)^2\le\E K_T^2$, the sum is at most $C_R/D_0+o(1)$ by \eqref{eq:visits}.

For near pairs use the single-segment phase bound $C_R\eps$. If the first time is before $2R_\eps+D_0$, the first-moment estimate and the deterministic bound on the number of segments in a fixed interval give cost $O_{R,D_0}(\eps^2 R_\eps)$. Later fix the first path. For the second path \eqref{eq:fixed} bounds the expected number of cap segments in the associated fixed interval by $o(1)$ uniformly in the piece and time, since the deterministic bound on that number is $C_{R,D_0}$ and a nonzero count requires a visit. Multiplication by $C_R\eps\E K_T=O_{R,h}(1)$ still gives $o(1)$. Let $D_0\to\infty$ to prove \eqref{eq:two}. In applications one first fixes the smoothing exponent for the past, then $k$, and only then the smoothing exponent in \eqref{eq:fixed}.

\subsection{The martingale identity}
Fix a slow time $t$ and a product $H_p$ of bounded smooth observations of the energies at finitely many times up to $t$. For a smooth bounded test $\varphi$ use $f(E,y)=\varphi(E^{i,y})-\varphi(E)$ and start the free count from the split state. Then at fixed $h$,
\begin{equation}\label{eq:future}
 \E[H_p X_f]=h\,\E[H_p\LL_i\varphi(E_t^\eps)]+o_\eps(1),
 \qquad \LL_i\varphi=\int Q_i\Delta_i\varphi .
\end{equation}

To justify the use of Lemma~\ref{lem:split}, expand the bath history before the split in ordered slow times, bath identities $a_j$ and velocity increments $u_j$. For a fixed history the velocity changes by translation, $v_j^+=v_j^-+u_j$. With $M_{T_a}$ the physical Maxwellian density and $\Lambda_\partial$ the total bath rate, the history weight against the time and increment differentials is
\begin{equation}\label{eq:history}
 \exp\left(-\int_0^t\Lambda_\partial(E_s^\eps)\,ds\right)
 \prod_j M_{T_{a_j}}(v_j^-+u_j)
 \left(1+\frac{|v_j^-|+|v_j^-+u_j|}{\sqrt2}\right).
\end{equation}
First bound the jump count, separate the prescribed times and impose smooth compact cutoffs on initial velocities and increments. Apply a smooth positive-annulus speed cutoff at the split \emph{before} the translation. Evaluate future marks on the translated state, using a slightly larger fixed annulus. These choices satisfy Lemma~\ref{lem:split}. In particular the hazard integral changes by at most
\[
 Cc_\eps\big(T\max|\Delta v|+(N+1)\max|\Delta t|\big)
\]
on a fixed itinerary in physical coordinates, by summing over the intervals of constant velocities. Each prescribed factor is Lipschitz on the retained compact set. A free count has a global bound $C_R(1+T)$ by the wall-count estimate and affine relative horizontal motion between fixed-wall hits. On one itinerary the Lipschitz costs of its marks sum over at most $N$ events. All bounds hold uniformly in the retained jump times and increments.

Apply \eqref{eq:split} for each prescribed history and integrate over its parameters. Their domains have bounded volume in slow jump times and increments for the fixed cutoffs. Use a common smoothing kernel for all retained histories. The resulting convolution acts on the \emph{aggregate} signed split law weighted by the past and the cutoffs. Its pre-convolution density is uniformly bounded relative to free volume on compact speeds by \eqref{eq:dom}, since the restrictions multiply the true history law by bounded weights. Extend by zero outside the legal domain, convolve and restrict only to the fixed walls. Relative to the free product reference this gives a bounded density with polynomial Lipschitz constant in the ball variables. Apply \eqref{eq:phase} and \eqref{eq:two}. Undo the convolution on the continuous compact-speed function $\LL_i\varphi$ by uniform continuity and the $O(\eps^P)$ boundary-strip volume. At $t=0$ one can instead replace legal initial positions by free positions at cost $O_n(\eps^3)O_R(1+T)$.

Removing the split speed cutoff for the free count costs $h\eta_R$ by \eqref{eq:dom} and free flux. On retained speeds the product of a discarded past event and the future count is controlled by Cauchy--Schwarz and the free second moment following \eqref{eq:gaps}. Large numbers of bath jumps are controlled by their expected count, and large increments by the initial energy and the sum of positive injections. On compact total energy the bath rates are bounded, so insufficient separation from each other or fixed times has probability tending to zero with the separation threshold. Taking the small-$\eps$ limit before relaxing the fixed cutoffs proves \eqref{eq:future}.

On the future block also run independent bath candidates frozen at the split energies. Their expected marked sum conditional on the split is $h\LL_\partial\varphi$. The true and free constructions agree through their first event. On either construction a block with $k\ge2$ events has $k\le2(k-1)$, and each of these $k-1$ successive gaps is counted by \eqref{eq:gaps}. Consequently
\begin{equation}\label{eq:mart}
\begin{split}
 \left|\E H_p\{\varphi(E_{t+h}^\eps)-\varphi(E_t^\eps)
                 -h\LL\varphi(E_t^\eps)\}\right|
 \le C_{H_p,\varphi}h\{\eta_R+C_R(h+\eps L_\eps)\}+o_\eps(1).
\end{split}
\end{equation}
The remainder is needed only for a fixed finite grid.

\subsection{Path convergence}
The initial energy and positive injections bound the energy supremum in probability. The count bound controls the number of jumps, \eqref{eq:gaps} controls small spacings, and $\E N(I)\le C|I|$ controls intervals at either endpoint and at any deterministic time. Restricting the height, count and minimum spacing gives relatively compact sets of step paths in $J_1$. Every subsequential limit is almost surely continuous at each prescribed time. Sum \eqref{eq:mart} over a fixed grid in $[t,t']$, pass to a path limit, refine the grid and finally let $R\to\infty$. For a grid of mesh $h$, the accumulated upper error after $\eps\downarrow0$ is at most $C(t'-t)(\eta_R+C_R h)$, since the grid is finite during that limit. The growth bound $|\LL\varphi|\le C_n(1+\sqrt{H_0})$ and \eqref{eq:dom} justify passage to expectations and the time integral. Thus
\[
 \E H_p\left\{\varphi(X_{t'})-\varphi(X_t)
             -\int_t^{t'}\LL\varphi(X_s)\,ds\right\}=0 .
\]
A monotone class argument extends the past tests. On bounded energy sets the kernel is weakly continuous with bounded rate. Localization and iteration of the holding time and transition kernel give uniqueness of the stopped martingale problem (equivalently use the bounded generator series after a continuous rate cutoff). Nonexplosion removes localization. This proves the path assertion of Theorem~\ref{thm:mechanical}.

\subsection{Collision times, bond labels and energies}\label{sec:records}
Record each event by its slow time, its bond label and the energy vectors immediately before and after the event. Give finite ordered lists the disjoint union topology over their lengths, with the usual product topology for a given length and discrete labels. These lists converge jointly with the energy path to the event list of $X$.

To see this, let $N_r$ count events of absolute transfer at most $r$. The flux comparison used in \eqref{eq:capflux}, now retaining the Gaussian velocity weights without a speed cutoff, gives
\begin{equation}\label{eq:smallmarks}
 \lim_{r\downarrow0}\limsup_{\eps\downarrow0}\E N_r([0,S])=0.
\end{equation}
Indeed, division by $c_\eps$ cancels the cap area up to a bounded factor. The remaining integral is dominated by a Gaussian weight times the relative speed. The set on which the squared horizontal velocities coincide is null. At a bath use \eqref{eq:dom} and integrate over the old and fresh energies in \eqref{eq:bath}. Their diagonal has zero mass as well. The same argument gives
\[
 \Prob\!\left\{\min_{1\le i\le n}\inf_{0\le t\le S} E_{i,t}^\eps<r\right\}
 \le C_{n,S}\sqrt r,\qquad 0<r<1 .
\]
It suffices to check initial energies and the two traces of each affected site. The outgoing bulk velocities are obtained by exchanging two components of a common Gaussian product. Integrating the linear speed weight with one site restricted to a ball of radius $\sqrt{2r}$ costs $O(r^{r_i/2})$. At a bath the corresponding gamma integrals give the same bound.

Each nonzero jump lies on one of the distinct lines generated by the two endpoint coordinate vectors and the differences of consecutive coordinate vectors. Its sup norm is the absolute transfer. At a threshold $r>0$ at which the limiting path almost surely has no jump of norm exactly $r$, $J_1$ convergence matches all jumps above $r$ in time and in both traces. Indeed, after aligning the clocks, the error in any jump vector is at most twice the uniform error of the paths. The bond label is then recovered by the nearest of the finitely many lines. There are almost surely no jumps at the endpoints. The limiting process has finitely many events, all with nonzero transfer almost surely, since its energies start and remain positive and its marks have densities there. Letting such thresholds decrease to zero and applying \eqref{eq:smallmarks} proves the assertion.

In particular, write $q_i(e,dy)$ for the image of $Q_i$ under the new piston energy $y$ in the bulk, or the new endpoint energy at a bath. In the limit, given the current state $e$, the waiting time $\tau$, bond $I$ and mark $Y$ of the next jump have law
\[
 \Prob_e\{\tau\in dt,\ I=i,\ Y\in dy\}
 = e^{-\Lambda(e)t}q_i(e,dy)\,dt .
\]
The convergence of the lists averages over the prescribed initial law and the baths. It makes no assertion of convergence conditional on an individual microscopic history.

\subsection{A closed chain at fixed total energy}\label{sec:closedmech}
When both baths are removed, the path and record conclusions hold with the bulk kernel alone for all the Maxwellian initial laws of Section~\ref{sec:mech}. The preceding proof applies with no prescribed bath increments or bath hazards. Total energy is conserved and the limiting rate is bounded on each energy shell.

We can also fix any $H_*>0$ and start with uniform legal positions and, independently, a velocity vector uniform on the sphere of radius $\sqrt{2H_*}$ in the full velocity space. The limiting initial energy fractions then have the Dirichlet law with parameters $(\alpha_i)_{i=1}^n$.

To prove this assertion, start with independent Maxwellian velocities at a common temperature. Write $H=\sum_i E_{i,0}^\eps$. Gaussian polar coordinates make the direction independent of $H$, and normalization of independent gamma variables gives the stated fractions. For $a=H_*/H$ the path
\[
  \widetilde E^\eps(t)=aE^\eps(\sqrt a\,t)
\]
has exactly the desired initial law and evolution, by homogeneity of elastic flights and reflections. On a compact subinterval of $0<H<\infty$ take a common larger observation interval. Evaluation at zero gives joint convergence with $H$. Conditional on the initial energies the limiting process has no jump at the prescribed endpoint $\sqrt a\,S$, so time rescaling and restriction preserve convergence of paths and records. Remove the compact restriction using the common law of $H$. Under scaling of all energies by $a$, the rates in \eqref{eq:Q} acquire the factor $\sqrt a$ and all post-collision energies scale by $a$. This identifies the rescaled limit.

The same result holds if the initial fractions are reweighted by any probability density in $L^1$ of the Dirichlet law, keeping the conditional directions and positions unchanged. Approximate the density in $L^1$ by bounded continuous densities and weight by the fractions at time zero. The error for bounded tests is uniform in $\eps$ by total variation. This argument does not prescribe every individual energy. The boundary rates in \eqref{eq:bath} lack the homogeneity used here.

\section{Passage of the mean current}\label{sec:passage}

Let $P_i(e)=\sum_{k\le i}e_k$, $P_0=0$, and
\[
 b_L(x)=\int(y-x)(1+\sqrt x+\sqrt y)\gamma_{1,T_L}(dy).
\]
Prefix conservation and the left bath compensator give exactly
\[
 \E\mathcal Q_i^\eps(S)=\int_0^S\E b_L(E_{1,t}^\eps)\,dt
            -\E P_i(E_S^\eps)+\E P_i(E_0^\eps).
\]
This includes the right bath at $i=n$. Since $b_L$ is continuous and of growth at most $C(1+x^{3/2})$, \eqref{eq:dom} and the finite-time convergence give
\begin{equation}\label{eq:transfer}
 \lim_{\eps\downarrow0}\E\mathcal Q_i^\eps(S)=\E\mathcal Q_i^X(S)
\end{equation}
for each fixed $n,S$. The argument avoids any continuity requirement on counting collision marks in the path topology.

For the limiting jump process take $V_2=\sum_{r=0}^{n-1}P^rH_0^2$ with $P$ the embedded transition. By \eqref{eq:drift},
\[
 H_0^2\le V_2\le C_n(1+H_0^2),\qquad
 \LL V_2=\Lambda(P^n H_0^2-H_0^2)\le C_n-c_n H_0^2 .
\]
Dynkin's formula stopped at high total energy and Fatou give
\[
 \E V_2(X_S)+c_n\int_0^S\E H_0(X_t)^2\,dt\le\E V_2(X_0)+C_n S.
\]
The occupation laws $\bar\mu_S=S^{-1}\int_0^S\operatorname{Law}(X_t)\,dt$ are tight for $S\ge1$ and uniformly integrate $b_L$. The semigroup preserves bounded continuous functions by continuous rate truncation, the bounded generator series and the uniform exit bound from compact initial sets. For fixed $u>0$ its action changes $\bar\mu_S(f)$ by at most $2u\|f\|_\infty/S$. Hence every limit is invariant and uniqueness gives $\bar\mu_S\Rightarrow\mu_n$. Moreover $\E H_0(X_S)/S\le C_n\sqrt{1+S}/S\to0$. Applying prefix conservation again yields
\[
 \lim_{S\to\infty}S^{-1}\E\mathcal Q_i^X(S)=\mu_n(b_L)=J_n .
\]
Together with \eqref{eq:transfer} and Theorem~\ref{thm:main} this proves \eqref{eq:ordered}. The current per unit physical time carries the additional factor $c_\eps$.

\subsection{Occupation laws and local equilibrium}\label{sec:occup}
Let $U_S$ be uniform on $[0,S]$ and independent of the dynamics. For each fixed $n$, the law of $E^\eps_{U_S}$ converges first to $\bar\mu_S$ as $\eps\downarrow0$ and then to $\mu_n$ as $S\to\infty$. The first assertion follows by integrating the finite-time convergence against bounded continuous tests, and the second was proved above. In particular, for windows $W_n$ of fixed length and starting parity with left endpoints $i_n/(n+1)\to u$, and bounded continuous $f$,
\begin{equation}\label{eq:orderedwindow}
 \lim_{n\to\infty}\lim_{S\to\infty}\lim_{\eps\downarrow0}
 \frac{1}{S}\int_0^S \E f\big((E_{i,t}^\eps)_{i\in W_n}\big)\,dt
 =\int f\,d\gamma_{T_*(u)}
\end{equation}
on the corresponding window. Here and below $n$ tends to infinity through even integers. The same ordered limits give convergence in law of the random measure $n^{-1}\sum_i E^\eps_{i,U_S}\delta_{i/n}$ to the deterministic measure $\tfrac34 T_*(u)\,du$. Indeed, the map to finite measures is continuous at fixed $n$, and Theorem~\ref{thm:main} identifies the final limit. For the component observables $h_i$, \eqref{eq:dom} and the occupation second-moment bound justify the first two passages by truncation. Thus the profile in Theorem~\ref{thm:main} also holds with $m_i$ replaced by $\E h_i(E^\eps_{i,U_S})$ in the same order of limits.

\subsection{Choice of time scale and stationary states}\label{sec:scope}
Write $A_{n,\eps,i}(S)=S^{-1}\E\mathcal Q_i^\eps(S)$. For any $\delta_n\downarrow0$ one can choose $S_n\ge n$ and then $0<\eps_n<1/n$ so that
\[
 \max_{0\le i\le n} n|A_{n,\eps_n,i}(S_n)-J_n|\le\delta_n .
\]
Indeed, use the long-time limit for the jump process with tolerance $\delta_n/(2n)$ on all the finitely many bonds, then use \eqref{eq:transfer} with the same tolerance. This selects observation times for the specified preparation.

Suppose instead that a stationary mechanical law has been selected for each $n,\eps$ and has integrable total energy and finite mean absolute transfers per unit time. Its stationary current in physical units is $J^{\rm phys}_{n,\eps}=c_\eps J^{\rm slow}_{n,\eps}$ by the clock convention in \eqref{eq:clock}. One sufficient additional estimate for passing to these currents is
\begin{equation}\label{eq:relax}
 \lim_{S\to\infty}\limsup_{\eps\downarrow0}
 \left|A_{n,\eps,0}(S)-J^{\rm slow}_{n,\eps}\right|=0
 \qquad\text{for each fixed }n .
\end{equation}
The triangle inequality, \eqref{eq:transfer} and the jump-process occupation limit would then imply $J^{\rm slow}_{n,\eps}\to J_n$ at fixed $n$. Choosing the error below $n^{-2}$ for some $\eps_n<1/n$ would give
\[
 |J^{\rm phys}_{n,\eps_n}-c_{\eps_n}J_n|
     =o(c_{\eps_n}/n).
\]
This implication provides no rate for a prescribed sequence. The comparison in \eqref{eq:dom} grows with $S$ and does not establish \eqref{eq:relax}.

There is a geometric reason to specify the class of stationary laws. For even $n\ge4$ put an interior ball, say site $3$, on the diagonal joining the two points $\pm(d,d)$ in its centered cell, where $d=1/2-\rho/\sqrt2$. These points lie on opposite circular arcs, with normal incidence along the diagonal. The other two disk centers have distance at least $1/\sqrt2$ from the line. For
\[
 0<\eps<x_*-d=\rho/\sqrt2-\lambda_0/2
\]
the entire periodic orbit lies strictly outside both contact caps. The upper bound is positive since $\rho<1/\sqrt2$. Choose any positive speed on this orbit and uniform time phase over one period. The two remaining subchains evolve independently, each with one bath. Give each uniform legal positions and independent Maxwellian velocities at its own bath temperature. These laws are invariant by preservation of volume and energy and by bath reversibility. All constraints involving the diagonal orbit are strict, so their product with its phase law is an invariant law of the full chain. The disconnected bonds carry zero current, hence so do all bonds by stationarity and energy conservation.

Varying the speed produces distinct singular invariant laws. Their supporting orbit has zero probability under the preparation of Section~\ref{sec:mech}. This construction leaves open the long-time law selected by that preparation and its conductivity at fixed positive contact depth.

\appendix
\section{A polynomial moment bound}\label{app:moment}

This appendix uses the fixed-$n$ moments of Section~\ref{sec:finite} and the smoothing construction alone. The polynomial power is deliberately coarse.

\begin{lemma}\label{lem:moment}
For $H_0$ under $\mu_n$, $\|H_0\|_{5/2}\le C n^4$.
\end{lemma}
\begin{proof}
Put $L=C_0 n^3$ with $C_0$ large, $R_0=L+H_0$, $R_+=L+H$, and $B_u=\E R_+^u$. In this proof $W=R_+$ in the bulk and $W=R_++y$ at a bath, with $y$ the energy of the new noisy vector. It is invariant under reversal. For $1\le u\le5/2$, Jensen gives $\E R_0^u\le B_u$, and
\[
 R_+^u\le R_0^u\exp(5\sigma |G|/\sqrt L+ 3\sigma^2|G|^2/L).
\]
Moments of $|G|^k$ times this exponential are at most $C_k n^{k/2}$ by the Gaussian square moment generating function (bound the linear term by $|G|^2/(8n)+50n\sigma^2/L$). Also $W^u\le R_+^u e^{uy/L}$ at a bath, whose new vector has uniformly bounded moments with this extra factor.

For either endpoint $j$,
\begin{equation}\label{eq:end}
 \E R_0^u x_j^{3/2}+\E R_+^u X_j^{3/2}\le C B_u .
\end{equation}
Indeed test the true stationary equation on $R_0^{u+1}$. Removing energy $x$ decreases it by at least $xR_0^u$, and adding the fresh energy $y_0$ increases it by at most $(u+1)y_0 R_0^u e^{uy_0/L}$. Integrate against the bath rates and absorb $C\sqrt x$ into $x^{3/2}/2+C'$. Summing the two ends bounds each one. The displayed Gaussian estimate transfers this to the noisy variables.

\smallskip
\noindent\emph{Weighted estimate.}
Let $\Gamma$ be the product velocity Gaussian with temperature $\theta_R$, let $\beta=1/\theta_R$, and put $f=d\lambda/d\Gamma$. In the bulk use $dm=d\Gamma$, $P=f(z)$, $P'=f(z')$. At a bath extend $dm$ by an independent reference target $v$ and take
\[
 P=f(z)c_a e^{\kappa_a y},\qquad P'=f(z')c_a e^{\kappa_a x},\quad
 \kappa_a=\beta-\theta_a^{-1}\ge0 ,
\]
where $x$ is the old noisy endpoint energy, $y=|v|^2$, and $c_a$ normalizes the target. Write $w_0$ for the full ideal rate. We claim
\begin{equation}\label{eq:weighted}
 \mathcal D_2:=\sum_i\int W^2 w_0\frac{(P-P')^2}{P+P'}\,dm
 \le C B_2 .
\end{equation}
Use the sitewise radial test
\[
 t=L+\beta^{-1}\log f,\qquad \Psi=(t_+)^3/3 .
\]
The convolution density bound gives $t\le R_++Cn\log(en)$. Thus $t_+,t'_+\le CW$. Orient each pair so $P\ge P'$ with half weight at equality, and set
\[
 \ell=\log(P/P'),\quad d_*=1-e^{-\ell},\quad
 r=\kappa_a(y-x)\ \text{at a bath},\quad r=0\ \text{in the bulk}.
\]
For $Q_*=\Psi-\Psi'$ we have $t-t'=\beta^{-1}(\ell-r)$ and $|Q_*|\le CW^2|\ell-r|$.

Consider first the ideal pairing $Pw_0d_*Q_*$. On $\ell<2r$ we have $y>x$ at a bath. Both the target $Pw_0W^2d_*^2$ and any negative contribution are bounded by $CPw_0W^2 y^2$, of integral at most $CB_2$ since $w_0\le1+2\sqrt y$. Otherwise $Q_*\ge0$. When $t\ge7W/8$, integrate the derivative of $\Psi$ over the last $\min(1,t-t')$ units below $t$. The length is at least $c d_*$ and the derivative at least $cW^2$. Hence $Q_*\ge cW^2d_*$.

The discarded target on $t<7W/8$ costs at most $CB_2$. For $y>W/16$ at a bath, the Gaussian target tail and \eqref{eq:end} give $CB_2 e^{-cL}$. Else, counting $y=0$ in the bulk, $\log f<\beta H-\beta W/16$. Multiplication by the reference density bounds the state density by $C^n e^{-cW}$, with an independent bath density if present. Integrating $W^2w_0$ and summing gives at most $L^2\exp(Cn-c'L)\le CB_2$ by increasing $C_0$.

\smallskip
\noindent\emph{Comparison with stationarity.}
The true pairing summed over oriented pairs is zero by \eqref{eq:smooth}. Its integrand is
\[
 [P(w_0+b)-P'(w_0+b')]Q_* .
\]
Both conditional rates are nonnegative and each is at least $1$ at a bath. Put $e(z)=\sigma\E(|G|\mid Z=z)$. By Lipschitz continuity and conditioning the fresh Gaussian,
\[
 |b|\le E=C\big(e(z)+\ind_{\rm bath}\sigma(1+\sqrt y)\big),
 \qquad |b'|\le E'
\]
with $E'$ the reversed bound. The Gaussian estimates above and conditional Jensen imply, per bond,
\[
 \int PW^2 E^k\,dm\le C(\sigma\sqrt n)^k B_2\quad(1\le k\le3),
 \qquad \int_{\rm bath}PW^2 w_0^3\,dm\le C B_2 ,
\]
where the second assertion follows from \eqref{eq:end}. The reversed estimates hold on the full space too.

We give the comparison in detail because the log density ratio is unbounded. The reverse error with $\ell$ costs $C\sigma\sqrt n B_2$ by $P'\ell^2\le CP$ and Cauchy--Schwarz. Terms with $|r|\le Cw_0^2$ at baths satisfy the same bound by H\"older. The forward error is covered by these estimates if $Q_*<0$ (then $\ell<r$) or $\ell\le1$. If $Q_*\ge0$, $\ell>1$ and $E\le w_0d_*/4$, it costs at most one quarter of the positive ideal pairing.

In the remaining region $w_0\le CE$. For a bulk swap the displacement is at most $Cw_0$. The reference density is invariant. The ratio of the two convolution densities is obtained by averaging the ratio of the two Gaussian kernels conditionally on $Z=z$. Jensen for the logarithm therefore gives
\[
 \ell\le C(w_0^2+w_0 e(z))/\sigma^2\le CE^2/\sigma^2.
\]
The forward error costs at most $C\sigma n^{3/2}B_2$ by the third moment of $E$. At a bath we instead discard the target here, at cost $C\int PW^2 E\,dm$. If the actual pairing is negative then $1\le w_0+b<e^{-\ell}(w_0+b')$, so $\ell\le w_0+E'$. Its negative part is at most
\[
 CP'W^2(w_0+E')(w_0+E'+w_0^2).
\]
Terms without $E'$ are bounded by $CPW^2 E(w_0+w_0^2)$ since $P'\le P$ and $w_0\le CE$. The other terms use the reverse moments. Their integrals together are $O(\sigma\sqrt n B_2)$. Summing the errors over all bonds costs at most $Cn^{5/2}\sigma B_2$ in addition to the absorbed fraction and discarded targets. This proves \eqref{eq:weighted}.

\smallskip
\noindent\emph{Return to the total energy.}
On internal bonds test against $(n-i)R_+^{3/2}d_i/w$ with $w$ from \eqref{eq:Q}. Its integrated sum is
\[
 \frac{\pi}{2}\E R_+^{3/2}
       \left(nX_1-\sum_j X_j/\alpha_j\right)
\]
by telescoping the means of the squared components. The sum of squared costs divided by $R_+^2$ is bounded by $Cn^2 B_{5/2}$ since $d_i^2/w\le(X_i+X_{i+1})^{3/2}$ and $\sum X_i^{3/2}\le H^{3/2}$. Weighted antisymmetric Cauchy--Schwarz, \eqref{eq:end} and \eqref{eq:weighted} give
\[
 B_{5/2}\le (L+Cn) B_{3/2}+Cn\sqrt{B_2 B_{5/2}} .
\]
Set $b_*=B_{5/2}^{2/5}$. By monotonicity of probability norms, $B_{3/2}\le b_*^{3/2}$ and $B_2\le b_*^2$. Hence
\[
 \sqrt{B_2B_{5/2}}\le b_*^{9/4},\qquad
 b_*^{5/2}\le (L+Cn)b_*^{3/2}+Cn\,b_*^{9/4}.
\]
Dividing by $b_*^{3/2}>0$ leaves the exponent $9/4-3/2=3/4$. Young's inequality with conjugate exponents $4/3$ and $4$ gives
\[
 b_*\le L+Cn+Cn\,b_*^{3/4}
     \le L+Cn+\tfrac12 b_*+C'n^4 .
\]
Since $L=C_0n^3$, absorption gives $b_*\le C''n^4$. Conditional Jensen yields $\|H_0\|_{5/2}\le B_{5/2}^{2/5}$, as required.
\end{proof}

\section{A closed-form decomposition for the alternating chain}\label{app:closed}

\begin{lemma}\label{lem:closed}
Let $h$ be a field in \eqref{eq:var}. Suppose that on each finite interval the sum of its pairings with the internal components of every continuous antisymmetric divergence-free block field supported on a compact band of positive total energy is zero. If $h\perp\G$, then $h$ is a multiple of $R$.
\end{lemma}
\begin{proof}
All pairings in this proof use the unit-temperature product and the corresponding jump measures. We first show that the restrictions of $h$ obtained by averaging over the exterior lie in the closure of the block gradients. On a compact band the block generator is bounded and reversible. The adjoint of the jump difference equals minus twice the outgoing rate integral on antisymmetric fields. The minorization of Lemma~\ref{lem:shell} contracts oscillations of a fixed power of the uniformized kernel on each shell. Scaling gives uniform contraction on compact positive bands (one can uniformize separately on each shell). The operator preserves continuity by \eqref{eq:Q}. Thus the centered Poisson equation
\[
 \LL_B g=\sum_{i\subset B}\int Q_i W_i
\]
for a continuous block field has a continuous solution by the uniformly convergent series of centered iterates. The right side has shell mean zero by reversal. Subtracting $\Delta_i g$ from $W_i$ gives its orthogonal projection onto the divergence-free fields. Continuity of this projection on the continuous test class, density in the edge norm and exhaustion by bands give the claimed closure.

\smallskip
\noindent\emph{Centered potentials.}
Write $S_i=x_i+x_{i+1}$, $r=\sqrt{S_i}$ and let $P_i$ condition on the other sites and $S_i$. The pair case of Lemma~\ref{lem:shell}, applied to arbitrary radial functions through the variance estimate in its proof, gives
\begin{equation}\label{eq:pairnorm}
 \E_{\gamma_1} r|(1-P_i)f|^2\asymp
 \E_{\gamma_1}\int Q_i(\Delta_i f)^2 .
\end{equation}
The upper bound uses the bounded rate on the unit shell. Thus there is a unique centered $z_i$ in $L^2(r\,d\gamma_1)$ with $h_i=\Delta_i z_i$ and $P_i z_i=0$. More precisely, in a finite interval pass to the limit in $(1-P_i)f$ for a common approximating sequence of block potentials. The resulting representatives are consistent under exterior averaging by independence and uniqueness. Their weighted norms are bounded by \eqref{eq:pairnorm}, so weighted martingale convergence on increasing blocks gives $z_i$. On each finite block the conditional representatives retain simultaneous approximation by a single potential.

\smallskip
\noindent\emph{Removing the weight.}
On the Gaussian lift use the Ornstein--Uhlenbeck average $M_t$ that replaces the velocity vector $v$ by $e^{-t}v+\sqrt{1-e^{-2t}}G$, where $G$ has the equilibrium velocity law. It preserves sitewise radiality and commutes with $P_i$ (a three-dimensional spherical average) and exterior averaging. For $0<t\le1$,
\[
 |M_t z_i|^2\le M_t(r|z_i|^2)M_t(r^{-1}),\qquad
 M_t(r^{-1})\le C/(r+\sqrt t).
\]
For the last bound scale the three-dimensional Gaussian by its standard deviation. At bounded translated centers use local integrability of the inverse radius. At large centers split at half the distance to the origin and use the Gaussian tail on the inner ball. Invariance now gives boundedness on the weighted space uniformly in $t$ and a bound into unweighted $L^2$ for fixed $t$. Approximation by continuous bounded cylinder functions gives strong convergence to the identity in the weighted space. Smoothing the common approximants gives simultaneous approximation in the unweighted space as well.

\smallskip
\noindent\emph{Fixed polynomial degree.}
Expand each smoothed representative in the orthogonal product basis
\[
 L_\eta(x)=\prod_j L_{\eta_j}^{(\alpha_j-1)}(x_j)
\]
of generalized Laguerre polynomials, with $\eta$ a finitely supported configuration of nonnegative integers. The one-variable generating function $(1-t)^{-\alpha}\exp(-xt/(1-t))$ gives
\[
 L_\ell^{(\alpha_i+\alpha_{i+1}-1)}(S_i)
 =\sum_{p=0}^\ell L_p^{(\alpha_i-1)}(x_i)L_{\ell-p}^{(\alpha_{i+1}-1)}(x_{i+1}).
\]
Thus at fixed total degree $k=\sum\eta_j$, $P_i$ averages coefficients over the splits of the pair degree with weights $\|L_\eta\|_2^2=\prod_j(\alpha_j)_{\eta_j}/\eta_j!$, where $(a)_m$ is the rising factorial. The basis is complete by polynomial density for the gamma law, for instance by uniqueness of the Laplace transform using its exponential moments. In a fixed block and degree the common potential property is exact by finite dimensionality.

The degree truncation converges in the weighted norm after smoothing. A degree $k$ basis element is in Gaussian chaos $2k$ by radial orthogonality, so $M_t$ acts by $e^{-2kt}$. For a degree $k$ component $p_k$, multiplication by each Gaussian coordinate raises or lowers chaos order by one with norm at most $C\sqrt{k+1}$, by the normalized Hermite recurrence. Thus $\E S_i p_k^2\le C(k+1)\E p_k^2$ and the $L^2(r\,d\gamma_1)$ norm loses at most a factor $C(k+1)^{1/4}$. This is summable against the exponential damping from the second half of the smoothing time, the first half giving unweighted square integrability.

\smallskip
\noindent\emph{The configuration graph.}
For $k\ge1$ regard $\eta$ as $k$ indistinguishable particles on $\mathbb Z$. An edge moves one particle between adjacent sites. Assign to this oriented edge the difference of the terminal and initial coefficients of the smoothed $z_i$ in degree $k$, where $i$ is the physical bond. Every finite cycle lies in a finite block. In that block the coefficients differ from a common potential by pair averages, which cancel in each difference. The cycle integral is zero. Connectedness gives a global potential $A$ by path integration. Simultaneous translation by two changes $A$ by a constant $c_k$, because the increments are covariant.

For fixed $k$ all basis norm squares are bounded above and below by positive constants depending only on $k$. The weighted variance among the at most $k+1$ splits of a fixed pair degree is equivalent to the sum of squared consecutive coefficient differences. Hence the sum of the two unweighted squared norms of the centered representatives is equivalent to the sum of squared increments on the graph modulo simultaneous translation by two. Each translated edge has one representative on the two physical bonds.

At $k=1$ subtract a linear potential to leave a two-periodic function. Since $L_1^{(\alpha-1)}(x)=\alpha-x$ and the formal difference $\Delta_i\sum_j j x_j$ equals $d_i$, the linear part gives a multiple of $d$. For $k\ge2$ take configurations with all successive gaps equal to $10m$, for $m=1,2,\ldots$. Move each particle twice to the right in a path of length $2k$. Different paths have disjoint edge sets in the quotient since the gaps deviate by at most two. Each path costs at least $c_k^2/(2k)$ counting repetitions, with multiplicity at most $2k$. Finite energy forces $c_k=0$.

\smallskip
\noindent\emph{Spatial approximation.}
For $k\ge2$ use the parity of the leftmost particle and the $k-1$ nonnegative successive gaps as quotient coordinates. The graph energy is equivalent to nearest-neighbor grid energy on two copies of $\mathbb Z_+^{k-1}$ with links between corresponding vertices. A particle move changes at most two gaps by one and possibly the parity. Conversely increase one gap by moving the particles to its right one step each, from right to left. Change parity alone by moving all particles one step. Reverse the paths for decreases. These simulations have bounded length and multiplicity for fixed $k$, since all intermediate vertices stay within bounded coordinate distance.

Let $r_*$ be the largest gap. Cut off linearly from one on $r_*\le N$ to zero on $r_*\ge2N$ after subtracting the mean on the annulus $N-2\le r_*\le2N+2$. The sum of squared deviations there is at most $C_kN^2$ times its grid energy. Indeed the annulus is a union of boxes with one coordinate in $[N-2,2N+2]$ and the others in $[0,2N+2]$. Apply the interval Poincar\'e inequality in each coordinate. Pairwise overlaps occupy a fixed fraction of each box, controlling differences of their means, and the links control the two layers. The cutoff gradient error is thus bounded in square by a constant times the energy tail, tending to zero.

A finitely supported quotient potential is realized by summing translates of a local polynomial, choosing one representative for each configuration orbit in its support. At fixed degree, \eqref{eq:pairnorm} and the Gaussian multiplication bound turn the coefficient approximation into edge norm approximation. Truncating polynomial values is legitimate by gamma moments. Degree zero vanishes by centering. Removing the spatial cutoff, the degree cutoff and then the smoothing gives $h\in\G+\operatorname{span}\{d\}$, a closed sum. Orthogonality to $\G$ gives the result.
\end{proof}

\section{Smoothing long billiard trajectories}\label{app:smooth}

We prove Lemma~\ref{lem:split}. The comparison pairs trajectories with the same initial and final \emph{positions}. Their initial velocities can differ. We first estimate the volume lost by removing near singularities, then control relative distortion on a domain on which continuation works in both directions.

\subsection{A margin for a whole history}\label{sec:margin}
Use physical time throughout this appendix. Include $0,T,s$, all kicks and all observation times in a finite list $\mathcal T$ of prescribed times. Combine coincident prescriptions, retaining the traces on both sides of a translation. On each intervening interval use the full list $\mathcal F$ of defining functions
\[
 F(q)=\frac{|q_j-c|^2-\rho^2}{2\rho},\qquad
 F(q)=X_j-L_j^-,\quad L_j^+-X_j,\qquad
 F(q)=\pm(X_j-x_k).
\]
Here $c$ runs over the four disk centers of ball $j$, $L_j^-,L_j^+$ are the two ends of a piston stroke, and the last list contains one function per adjacent ball and piston, positive on the legal side. The cell stays away from the sides of its defining square because $\rho>1/2$. Thus the circle equations cover whole arcs up to their endpoints. Keep the contact equations after the split and record \emph{both} directions of transparent crossing in the itinerary, even though only inward crossings carry marks. For an isolated ball keep just its circle equations.

Take $V_0$ larger than the initial velocity support and work on $|v_0|\le V_0+2$. All segment speeds are bounded by a common constant, by energy conservation between the finitely many bounded translations. At fixed $\xi$ call a path surviving if its split translation stays inside the fixed walls. For a regular surviving path define $\mathfrak m$ as the minimum of the following quantities, with each flight cut at prescribed times:
\begin{align*}
 &|F(q)| &&\text{at every prescribed trace, for every face},\\
 &|F(q)|+|G(q)| &&\text{on every closed flight, for }F\ne G,\\
 &|F(q)|+|\nabla F(q)\cdot v| &&\text{on every closed flight, for every }F .
\end{align*}
At a reflection the two incident segments supply their own velocity traces. On a regular itinerary the event times depend smoothly on the data by the implicit function theorem. Parameterizing each closed segment by $[0,1]$ shows that $\mathfrak m$ is continuous there.

\medskip
\noindent\emph{Volume estimate.}
Let $a=\eps^B$ with $B>b_0+1$. For each fixed $\xi\in[0,1]$ and fixed $A>0$ we claim
\begin{equation}\label{eq:badvolume}
 \operatorname{vol}\{ |v_0|\le V_0+2,\ \text{surviving},\
                     \mathfrak m\le Aa\}
 \le C_A(1+T)a .
\end{equation}
The estimate includes the exceptional singular paths by assigning them margin zero. It is uniform in the allowed prescribed data. No union over the continuum of values of $\xi$ is taken.

At a fixed time on either trace the pushforward of surviving initial volume is bounded by phase volume. Each free or reflecting time map preserves volume and is invertible almost everywhere. A prescribed translation is injective with Jacobian one, and restricting its image by killing only decreases the bound. At a fixed trace a single strip $|F|\le C a$ has volume $O(a)$. For two different faces the joint strip has volume $O(a^2)$ uniformly in small $\eps$. Indeed, two adjacent circles of the same cell have centers at distance one and meet transversely, and opposite circles stay apart since $2\rho<\sqrt2$. Functions on disjoint coordinates have independent normals. A contact equation has a piston component transversal to a ball wall and a ball component transversal to a piston stop. Two distinct contact equations sharing a particle have independent normals because their other particles differ. The parallel stops of one piston are separated by at least $\lambda_0$. These facts give the bound by using the two defining functions as local coordinates, with uniform Jacobian bounds. The strip $|F|+|\nabla F\cdot v|\le C a$ also has volume $O(a^2)$ by integrating one velocity coordinate in the normal direction.

Subdivide each prescribed interval separately into pieces of duration at most $a$, using its inward time traces at its endpoints. At a simultaneous-proximity witness, both defining functions are $O(a)$ at the preceding grid point by bounded speed, regardless of intervening reflections. At a grazing witness for $F$, there are two possibilities. If another face $G$ occurs between that grid point and the witness, both $F$ and $G$ are $O(a)$ at the grid point. Otherwise the absolute normal component $|\nabla F\cdot v|$ varies at bounded rate along flights and is preserved at each event on $F$, including transparent passage. It therefore remains $O(a)$ at the grid point. This argument requires no bound on the number of reflections in a grid interval. The $O(1+T/a)$ grid points cost $O((1+T/a)a^2)$, and the finitely many prescribed traces cost $O(a)$. This proves \eqref{eq:badvolume}.

\medskip
\noindent\emph{Regularity and closure.}
On $\mathfrak m\ge a$ all incidence speeds in the normal direction are at least $ca$. Two successive events with no prescribed time between them cannot have the same face. After reflecting off a disk the defining quadratic increases along the outgoing ray, and an affine defining function cannot cross zero twice on one flight. At an event every other face has absolute defining value at least $a$. Bounded speed therefore separates consecutive events by at least $ca$. The prescribed-trace bound gives the same separation from a prescribed time, and the prescribed times themselves are separated by assumption. With
\[
 L=2+T+a^{-1},
\]
the total number $N$ of segments and events is at most $C(1+T)/a\le CL^2$.

For fixed $\eps$ and fixed prescribed data, a sequence of these paths with bounded initial velocities and converging parameters has a subsequence with a common ordered list of event labels and orientations. Pass to limits of the initial data, the separated times and the two traces of each event. Reflection and translation laws pass to the limit by the nonzero normal speeds. No extra zero of a defining function can occur inside a limiting flight. A tangency violates the third margin, while a transverse zero changes sign and hence would already occur in the approximating flights. This also handles an unrecorded transparent crossing. At a recorded event an additional zero violates the second margin, including at either endpoint of an arc. At a prescribed time the first margin excludes any zero on either side, in particular a point on the boundary of the surviving domain. Thus the limit is a regular surviving path in the same itinerary. This compactness statement is needed for continuation even though the number of possible itineraries need not be uniform in $\eps$.

\subsection{Variation at fixed endpoint positions}

Write $\delta=|u|+|w|$. All estimates below are local on an itinerary with $\mathfrak m>a$ and initial velocity in the buffer. We derive bounds for the entire continuation from these local estimates.
Let $J$ denote position variation at equal clock time. At a regular reflection let $n_f$ point into the allowed region, $v\cdot n_f<0$, and set
\[
 R_f=I-2n_fn_f^{\mathsf T},\qquad
 P_f=I-\frac{v n_f^{\mathsf T}}{v\cdot n_f}.
\]
Differentiating the contact equation gives the time variation $-n_f^{\mathsf T}J^-/(v\cdot n_f)$ and the point variation $P_fJ^-$. Differentiating the reflected velocity and synchronizing clocks gives
\begin{equation}\label{eq:jacobi}
 J^+=R_fJ^-,\qquad
 \dot J^+=R_f(\dot J^-+K_fJ^-),\qquad
 K_f=2|v\cdot n_f|P_f^{\mathsf T}(Dn_f)P_f\succeq0 .
\end{equation}
The scatterers are dispersing cylinders, and the planar faces give $K_f=0$. A transparent crossing does not change the variation. A prescribed velocity increment has identity derivative in the phase variables. In an orthogonal frame obtained by undoing successive reflections, $J$ is piecewise affine with derivative jumps $K_jJ$ for orthogonal conjugates $K_j$ of $K_f$.

For a homogeneous variation vanishing at both endpoints, integration by parts yields $\mathcal A(J,J)=0$ where
\[
 \mathcal A(Y,Z)=\int_0^T\dot Y\cdot\dot Z\,dt+
                  \sum_jY(t_j)^{\mathsf T}K_j Z(t_j).
\]
Hence $J=0$ and the initial-velocity to final-position derivative is invertible. The inverse function theorem gives local continuation in $\xi$ at fixed $q_0,q_T$. The orthogonal frame for the variational equation is chosen separately along each reference orbit. For this variation there are extra jumps $[J]=\widetilde u$ and $[\dot J]=\widetilde w$ at the split, with tildes indicating the orthogonal frame. Let $g$ be zero before $s$ and decrease linearly from $\widetilde u$ to zero after $s$. Then $Y=J-g$ is continuous and vanishes at both ends. For continuous zero-endpoint tests, using piecewise derivatives,
\[
 \mathcal A(Y,Z)=-\widetilde w\cdot Z(s)-\mathcal A(g,Z),\qquad
 \sqrt{\mathcal A(Y,Y)}\le\sqrt T\,|w|+\sqrt{\mathcal A(g,g)} .
\]
Here $\|Y\|_\infty\le\sqrt T\sqrt{\mathcal A(Y,Y)}$ and $\|\dot g\|_2^2\le\delta^2/(T-s)$ for the piecewise derivative. By the margin bounds, $\|K_j\|\le CL^2$ and $\mathcal A(g,g)\le C(L+L^4)\delta^2$. Segment length bounds now give
\[
 \|J\|_\infty\le CL^3\delta,\qquad
 \|\dot J\|_\infty\le CL^4\delta .
\]
The time, point and normal variations are bounded by $CL^4\delta$. Differentiation of $P_f,K_f$ costs at most $CL^6\delta,CL^8\delta$, respectively. These estimates concern corresponding segments, with the event times themselves among the variables being compared.

For relative volume distortion put $U=\partial q/\partial v_0$, $V=\partial v/\partial v_0$ at fixed $q_0$ and $B_*=VU^{-1}$ after the initial flight. At its end $U=d_0 I$, $B_*=I/d_0$ for flight duration $d_0$. Reflection and flight of duration $d$ give the updates
\[
 \begin{array}{lll}
 U\mapsto R_f U,&& B_*\mapsto R_f(B_*+K_f)R_f^{\mathsf T},\\
 U\mapsto(I+d B_*)U,&& B_*\mapsto B_*(I+d B_*)^{-1}.
 \end{array}
\]
The matrices $B_*$ remain positive semidefinite. Their norms are bounded by $1/d\le CL$ after a flight and by $CL^2$ after a reflection. The differential of the flight update in $B_*$ is multiplication on both sides by $(I+dB_*)^{-1}$, a contraction. The duration derivative is minus the square of the updated matrix. In the reflection update the previous derivative is only orthogonally conjugated. Each step therefore adds at most $CL^8\delta$ to the derivative bound, giving $\|\partial_\xi B_*\|\le CL^{10}\delta$. If $D$ is the configuration dimension and $B_j$ the matrices at flight starts, we obtain
\begin{equation}\label{eq:dist}
 \log|\det U_T|=D\log d_0+\sum_{j\ge1}\log\det(I+d_j B_j),
 \qquad |\partial_\xi\log|\det U_T||\le CL^{13}\delta .
\end{equation}
Indeed the reflected matrix derivative consists of an orthogonal conjugate of the old derivative, the derivative of $K_f$, and two terms bounded by $C\|B_*+K_f\|\|\partial_\xi R_f\|$. The duration contribution in a flight is at most $CL^2|\partial_\xi d|$. Each logarithm costs at most $C(|\partial_\xi d_j|\|B_j\|+d_j\|\partial_\xi B_j\|)\le CL^{11}\delta$ by the trace formula. There are at most $CL^2$ terms. Identity updates can be inserted at all prescribed times and transparent crossings.

\subsection{Continuation in both directions and comparison of integrals}
All derivatives along $\xi$ above keep $q_0,q_T$ fixed. Their bounds apply locally as long as $\mathfrak m>a$ and $|v_0|<V_0+2$. Reparameterize each flight by linear interpolation of its endpoints over $[0,1]$. The bounds on the endpoint variations and segment velocities show that, on any such continuation, the defining functions and the normal components in the definition of $\mathfrak m$ have Lipschitz constant at most $CL^4\delta$ in $\xi$. The same holds for the minimum, since the bound is uniform over all faces, segments and interpolation parameters. In particular
\begin{equation}\label{eq:marginmove}
 |\mathfrak m(\xi)-\mathfrak m(\xi')|
   +|v_0(\xi)-v_0(\xi')|\le CL^4\delta|\xi-\xi'|.
\end{equation}
The use of corresponding points on the segments avoids comparing velocities at an absolute time lying between two displaced reflection times.

Choose $\delta$ so that $CL^4\delta<a/2$ and $CL^{13}\delta<1/2$. From either $\xi=0$ or $\xi=1$ start with $\mathfrak m>2a$ and $|v_0|<V_0+1$. On the maximal local continuation at the two fixed endpoint positions, \eqref{eq:marginmove} keeps the margin above $3a/2$ and the initial speed below $V_0+3/2$. If continuation stopped before reaching the opposite parameter endpoint, the Lipschitz bound would give a limiting initial velocity. The closure argument in Section~\ref{sec:margin} gives a regular limiting trajectory with these same endpoint positions. Invertibility of $U_T$ would extend it, a contradiction. This proves continuation for the full parameter interval starting at \emph{either} end.

Let $\mathcal D_0$ consist of the initial states at $\xi=0$ admitting continuation throughout $[0,1]$ with $\mathfrak m>a$ and $|v_0|<V_0+2$ throughout. Define $\mathcal D_1$ in reverse. These are open sets in the regular initial domain. Indeed, each such continuation has positive slack by compactness in $\xi$ and can be covered by finitely many overlapping local inverse charts for
\[
  (\xi,q_0,v_0)\longmapsto(\xi,q_0,q_T).
\]
The charts continue nearby data along the same path of parameters. Continuation gives a map $\Phi:\mathcal D_0\to\mathcal D_1$. If two continuations have the same final initial state $(q_0,v_0(1))$, they have the same $q_T$ and agree locally under reverse continuation. Uniqueness in the inverse charts then makes them agree throughout. The reverse construction is an inverse, so $\Phi$ is a bijection. This does not require global uniqueness of a trajectory between two prescribed positions.

In an endpoint chart the initial velocity Jacobian at fixed $q_0$ is $U_T(1)^{-1}U_T(0)$. Since $q_0$ is unchanged, \eqref{eq:dist} gives the full volume ratio
\[
 |\det D\Phi|=\frac{|\det U_T(0)|}{|\det U_T(1)|}
            =1+O(L^{13}\delta).
\]
One may partition $\mathcal D_0$ measurably into disjoint pieces subordinate to a countable chart cover. Their images are disjoint by injectivity. The relative error is integrated against the original volume, which is bounded independently of $\eps$, with no factor for the number of itineraries.

By two-sided continuation, the surviving part of the observation support outside each $\mathcal D_j$ has margin at most $2a$ up to null sets. Its integral costs $C\eps^{-b}(1+T)a$ by \eqref{eq:badvolume}. On $\mathcal D_0$ the change of the observation is bounded by $C\eps^{-b}(1+N)^m L^4\delta$, including the change of the initial density. Changing variables with $\Phi$ now yields
\begin{equation}\label{eq:splitcost}
 \left|\int A_1\,dz_0-\int A_0\,dz_0\right|
 \le C\eps^{B-2-b}+C\eps^{-b}L^{13+2m}\delta .
\end{equation}
Choose $B>M+b+b_0+5$ first, then $P>M+b+(16+2m)(B+2)$. Since $L\le C\eps^{-(B+2)}$, the two smallness conditions on $\delta\le\eps^P$ hold for small $\eps$ and both errors are $O(\eps^M)$. This proves Lemma~\ref{lem:split}.\hfill$\square$

\section*{Use of generative AI}
OpenAI's ChatGPT and Codex were used in developing mathematical arguments, checking calculations, drafting the English text and preparing the \LaTeX{} source.

\end{document}